\documentclass[11pt,a4paper]{article}
\usepackage[english]{babel}
\usepackage[utf8]{inputenc}
\usepackage[T1]{fontenc}
\usepackage{lmodern}
\usepackage{amsmath,amssymb,amsthm}
\usepackage[margin=2.5cm]{geometry}
\usepackage[numbers,sort&compress]{natbib}
\usepackage{xcolor}
\usepackage{booktabs}
\usepackage{tikz}
\usetikzlibrary{arrows.meta}
\usepackage{hyperref}
\hypersetup{colorlinks=true,linkcolor=blue,citecolor=green!50!black,urlcolor=cyan}

\newtheorem{theorem}{Theorem}[section]
\newtheorem{lemma}[theorem]{Lemma}
\newtheorem{corollary}[theorem]{Corollary}
\newtheorem{proposition}[theorem]{Proposition}
\newtheorem{conjecture}[theorem]{Conjecture}
\theoremstyle{definition}

\newtheorem{example}[theorem]{Example}
\theoremstyle{remark}
\newtheorem{remark}[theorem]{Remark}

\newcommand{\F}{\mathcal{F}}
\newcommand{\w}{\mathbf{w}}
\newcommand{\kk}{\mathbf{k}}
\DeclareMathOperator{\invo}{invo}
\DeclareMathOperator{\sgn}{sgn}
\DeclareMathOperator{\comp}{comp}

\title{On matching polynomials and matching matrices of graphs}
\author{Jhon Jader Mira-Alban\'es\\[2pt]
\small Departamento de Matem\'aticas, Universidad Nacional de Colombia, Medell\'in, Colombia\\
\small \texttt{jjmira@unal.edu.co}}
\date{}

\begin{document}
\maketitle

\begin{abstract}
We study the bivariate matching polynomial $M(G;\w)$ of a graph within Farrell's framework of $\F$-polynomials, through the matching matrix $A(G,\lambda,\w)=w_1I+sB$ of a labelled graph, where $s^2=w_2$ and $B$ is the skew-adjacency matrix of the acyclic orientation induced by the labelling $\lambda$. Reading the signs of even cycles from the order inversions (anti-excedances) of permutations, we express $\det A(G,\lambda,\w)$ as $M(G;\w)$ plus a signed sum, over families $C$ of disjoint even cycles, of terms $w_2^{|V(C)|/2}M(G-C;\w)$, a weighted form of a theorem of Hou and Lei, together with its inversion. Our main results concern good labellings, those for which $\det A(G,\lambda,\w)=M(G;\w)$. We show that a graph has no even cycles if and only if all its labellings are good, strengthening a result of Cavers et al.; the proof averages over labellings and uses Eulerian polynomials and tangent numbers. We prove that the gem $K_1\vee P_4$ is the smallest graph with an even cycle and a good labelling. Finally, we show that the average of the determinant over all labellings is Farrell's cycle--matching polynomial with cycle weights given by the coefficients of $\tanh x$, whereas the average over all orientations is $M(G;\w)$; we conjecture that the former is real-rooted, and relate it to polynomial reconstruction of unicyclic graphs. Along the way we give direct proofs of basic identities for $\F$-polynomials and revisit Godsil's divisibility theorem for path trees.
\end{abstract}



\section{Introduction}

Let $G$ be a graph with $n$ vertices and $m$ edges. For a non-negative integer $k$, a \emph{$k$-matching} of $G$ is a set of $k$ pairwise disjoint edges of $G$. The number of $k$-matchings of $G$ is denoted by $p(G,k)$, with $p(G,0)=1$. The \emph{acyclic polynomial} (or matching polynomial) of $G$ is
\begin{equation}\label{eq:acyclic}
	M_G(x)=\sum_{k=0}^{\lfloor n/2\rfloor}(-1)^{k}\,p(G,k)\,x^{n-2k},
\end{equation}
and the \emph{acyclic polynomial without sign} is $\widetilde{M}_G(x)=\sum_{k}p(G,k)\,x^{n-2k}$. Clearly $\widetilde{M}_G(0)$ is the number of perfect matchings of $G$ (zero when $n$ is odd) and $\widetilde{M}_G(1)$ is the total number of matchings of $G$, the \emph{Hosoya index} \cite{Hosoya1971}. Moreover $M_G(x)=(-i)^{n}\widetilde{M}_G(ix)$, where $i=\sqrt{-1}$, because $(ix)^{n-2k}=i^n(-1)^k x^{n-2k}$.

Several equivalent versions of this polynomial were introduced independently: by Hosoya \cite{Hosoya1971}, by Gutman and coauthors in the theory of topological resonance energy \cite{Gut-77*}, by Aihara \cite{A-1976}, and by Heilmann and Lieb in the theory of monomer--dimer systems, who proved that all its roots are real \cite{HeilmannLieb1972}. Farrell proposed the name \emph{matching polynomial} \cite{Far-79} and placed it within his class of $\F$-polynomials \cite{Far2-79}. For forests it equals the characteristic polynomial of the adjacency matrix \cite{Gut-77*}; for paths, cycles, complete graphs and complete bipartite graphs it gives Chebyshev, Hermite and Laguerre polynomials \cite{God-81, Godsil1993, MyC}; it satisfies complementation identities going back to Riordan's rook polynomials \cite{Riordan1958, Zaslavsky1981, GodsilHermite1981}; and Godsil showed that the matching polynomial of a connected graph divides that of its \emph{path tree} \cite{Godsil1981}. Generalizations include the higher-order matching polynomial of Araujo, Estrada, Morales and Rada, which counts disjoint paths with $t$ edges \cite{HOP-2002}. Perfect matchings are important in chemistry, where they are the Kekulé structures \cite{CPM}, and in graph theory \cite{LovaszPlummer}; since counting them is $\#\mathrm{P}$-complete \cite{Valiant1979}, structural identities and determinantal expressions for the matching polynomial are of interest.

\paragraph{Main results.} Following Wahid \cite{Wa}, we associate with a labelled graph $(G,\lambda)$ its \emph{matching matrix} $A(G,\lambda,\w)$, defined in~\eqref{eq:A}, whose determinant is a polynomial in $w_1$ and $w_2$. We call $\lambda$ \emph{good} if $\det A(G,\lambda,\w)=M(G;\w)$, where $M(G;\w)$ is the bivariate matching polynomial~\eqref{eq:M}, which carries the same information as $M_G(x)$. Our main results are the following.
\begin{itemize}
	\item Theorem~\ref{thm:converse}: a graph has no even cycles if and only if all its labellings are good. This strengthens, for the acyclic orientations induced by labellings, a result of Cavers et al.\ \cite{Cavers2012}. We give two proofs: one by averaging over labellings, which brings in the Eulerian polynomials and the tangent numbers, and a combinatorial one by transpositions of labels, valid when some shortest even cycle has no chords (Proposition~\ref{prop:chordless}).
	\item Proposition~\ref{prop:small}: the gem $K_1\vee P_4$ is the smallest graph with an even cycle and a good labelling.
	\item Theorem~\ref{thm:average}: the average of $\det A(G,\lambda,\w)$ over all labellings is Farrell's cycle--matching polynomial $\F_{\mathrm{cyc}}$, with cycle weights given by the coefficients of $\tanh x$, whereas the average over all orientations is $M(G;\w)$ (Proposition~\ref{prop:orient-average}, a known result \cite{YanYehZhang2005, GongXu2012, GMO2019}). This leads to Conjecture~\ref{conj:Abar-real} on real roots, and to a question on polynomial reconstruction for unicyclic graphs.
\end{itemize}
A feature of our approach is that we work with labellings rather than with arbitrary orientations: signs are read off from the order inversions (anti-excedances) of permutations, and averaging over labellings brings in Eulerian polynomials and tangent numbers, which do not appear when one averages over all orientations. These results rest on an expression of $\det A(G,\lambda,\w)$ as $M(G;\w)$ plus a signed sum over families of disjoint even cycles, with signs read off from the labelling through order inversions (Theorem~\ref{thm:det}), and on its inversion (Corollary~\ref{Alg}). For $w_2=1$, Theorem~\ref{thm:det} is equivalent to the description of the characteristic polynomial of skew-adjacency matrices due to Hou and Lei \cite{HouLei2011} (Remark~\ref{rem:literature}); an expression of the shape of Corollary~\ref{Alg}, with undetermined signs, appears in Wahid's work (Remark~\ref{rem:wahid}). As a consequence we obtain a short proof of the Heilmann--Lieb theorem (Corollary~\ref{cor:HL}). Good labellings and orientations of complete bipartite graphs, which lead to the Markov equation, are studied in a companion paper \cite{MiraAlbanesKrm}.

Good labellings play for the matching polynomial a role similar to that of Pfaffian orientations for perfect matchings \cite{Kasteleyn1963, RST1999}: once a good labelling of $G$ is known, $M(G;\w)$, whose computation is $\#\mathrm{P}$-hard in general \cite{Valiant1979}, is a determinant and can be computed in polynomial time. Which graphs admit a good labelling is an open question (Remark~\ref{rem:goodcomp}). Theorem~\ref{thm:average} and Proposition~\ref{prop:orient-average} belong to the circle of ideas around the theorem of Godsil and Gutman that the average of the characteristic polynomials of the signed adjacency matrices of $G$ is its matching polynomial \cite{God-81}; this theorem, together with the real-rootedness of such averages, is the starting point of the method of interlacing families of Marcus, Spielman and Srivastava \cite{MSS2015}, and motivates Conjecture~\ref{conj:Abar-real}.

\paragraph{Organization.} Section~\ref{sec:farrell} reviews Farrell's $\F$-polynomials and gives direct proofs of their basic recurrences, of the differential identity and of two Euler-type identities. Section~\ref{sec:pathtree} recalls Godsil's divisibility theorem, whose connectedness hypothesis is necessary. Section~\ref{sec:det} studies the determinant of the matching matrix, Section~\ref{sec:good} good labellings, and Section~\ref{sec:average} the average over labellings.

\section{Farrell's $\F$-polynomials}\label{sec:farrell}

All graphs are finite and simple. A \emph{subgraph} of $G$ is a pair $(V',E')$ with $V'\subseteq V(G)$ and $E'\subseteq E(G)$ consisting of edges with both ends in $V'$. For a subgraph $F$ of $G$ we write $G-F$ for the subgraph obtained by deleting the vertices of $F$ together with all edges incident with them; for a vertex $v$ and an edge $e$, $G-v$ deletes $v$ and its incident edges, and $G-e$ deletes only the edge $e$.

Let $\F$ be a family of connected graphs and let $\w$ assign a weight (usually an indeterminate) to each member of $\F$, isomorphic members receiving equal weights. An \emph{$\F$-cover} of $G$ is a spanning subgraph of $G$ all of whose components are isomorphic to members of $\F$. Following Farrell \cite{Far2-79}, the \emph{$\F$-polynomial} of $G$ is
\begin{equation}\label{Farrell}
	\F(G;\w)=\sum_{C}\ \prod_{\alpha}\w(\alpha),
\end{equation}
where the sum runs over all $\F$-covers $C$ of $G$ and the product over all components $\alpha$ of $C$. By convention, the graph with no vertices has $\F$-polynomial $1$.

\subsection{The matching polynomial}

When $\F$ consists of the graphs $K_1$ and $K_2$, with weights $w_1$ and $w_2$, an $\F$-cover with $k$ edges is a $k$-matching together with the $n-2k$ uncovered vertices, and we obtain the \emph{(bivariate) matching polynomial}
\begin{equation}\label{eq:M}
	M(G;\w)=\sum_{k=0}^{\lfloor n/2\rfloor}p(G,k)\,w_1^{n-2k}w_2^{k}.
\end{equation}
It determines and is determined by the acyclic polynomial, since $M_G(x)=M(G;x,-1)$ and $M(G;w_1,w_2) = (\sqrt{-w_2})^{\,n} M_G\big(w_1/\sqrt{-w_2}\big)$. Many other graph polynomials are specializations of $\F$-polynomials; for instance, using the family of cliques one obtains connections between the matching polynomial and the chromatic polynomial \cite{BCyM}.

\subsection{General properties of $\F$-polynomials}

Let $F_1,\dots,F_p$ be representatives of the isomorphism classes of $\F$, with weights $w_1,\dots,w_p$, numbers of vertices $r_1,\dots,r_p$ and numbers of edges $m_1,\dots,m_p$. Then $\F(G;\w)$ is a polynomial in $\w=(w_1,\dots,w_p)$. From now on we assume that $F_1=K_1$, so $r_1 = 1$ and $m_1 = 0$. A \emph{copy} of $F_j$ in $G$ is a subgraph of $G$ isomorphic to $F_j$.

For a tuple $\kk=(k_2,\dots,k_p)$ of non-negative integers, a \emph{$\kk$-cover} of $G$ is an $\F$-cover with exactly $k_j$ components isomorphic to $F_j$ for each $j\ge 2$. Counting vertices, such a cover has exactly $k_1 := n-\mathbf{r}\cdot\kk$ components isomorphic to $K_1$, where $\mathbf{r}\cdot\kk=\sum_{j\ge2}r_jk_j$. Let $f(G;\kk)$ be the number of $\kk$-covers of $G$, and write $\w_2^{\kk}=w_2^{k_2}\cdots w_p^{k_p}$. Grouping the terms of~\eqref{Farrell},
\begin{equation}\label{Split Farrell}
	\F(G;\w)=\sum_{\kk}f(G;\kk)\,w_1^{\,n-\mathbf{r}\cdot\kk}\,\w_2^{\kk}.
\end{equation}
Clearly, the coefficient of $w_1^n$ is $f(G;\mathbf{0})=1$, corresponding to the cover by isolated vertices; if $\mathbf{e}_j$ denotes the tuple with $1$ in the position of $k_j$ and $0$ elsewhere, then $f(G;\mathbf{e}_j)$ is the number of copies of $F_j$ in $G$, because each copy extends in a unique way to a cover by adding isolated vertices; and $f(G;\kk)=0$ whenever $\mathbf{r}\cdot\kk>n$. Moreover:
\begin{enumerate}
	\item $\F(G;\w)$ is weighted-homogeneous of degree $n$ when $w_j$ is given degree $r_j$, that is,
	\begin{equation}\label{eq:homog}
		\F(G;\lambda w_1,\lambda^{r_2}w_2,\dots,\lambda^{r_p}w_p)=\lambda^{n}\F(G;\w),
	\end{equation}
	and consequently $\F(G;\w)=w_1^{n}\,\F\big(G;1,w_1^{-r_2}w_2,\dots,w_1^{-r_p}w_p\big)$.
	\item $\F$ is multiplicative: if $G=G_1\sqcup G_2$, then $\F(G;\w)=\F(G_1;\w)\,\F(G_2;\w)$, because the members of $\F$ are connected and therefore every $\F$-cover of $G$ is the union of an $\F$-cover of $G_1$ and one of $G_2$.
\end{enumerate}

\begin{theorem}\label{T3}
	Let $G$ be a graph.
	\begin{enumerate}
		\item If $e$ is an edge of $G$, then
		\begin{equation}\label{T3a}
			\F(G;\w)=\F(G-e;\w)+\sum_{j=2}^{p}w_j\sum_{F^{(j)}}\F(G-F^{(j)};\w),
		\end{equation}
		where the inner sum runs over the copies $F^{(j)}$ of $F_j$ in $G$ such that $e$ is an edge of $F^{(j)}$.
		\item If $v$ is a vertex of $G$, then
		\begin{equation}\label{T3b}
			\F(G;\w)=w_1\F(G-v;\w)+\sum_{j=2}^{p}w_j\sum_{F^{(j)}}\F(G-F^{(j)};\w),
		\end{equation}
		where the inner sum runs over the copies $F^{(j)}$ of $F_j$ in $G$ such that $v$ is a vertex of $F^{(j)}$.
	\end{enumerate}
	Here $G-F^{(j)}$ denotes the graph obtained from $G$ by deleting the vertices of $F^{(j)}$.
\end{theorem}

\begin{proof}
	(1) Fix a tuple $\kk$; we use the convention $f(H;\kk')=0$ if some entry of $\kk'$ is negative. The $\kk$-covers of $G$ are of two disjoint kinds: those in which $e$ is an edge of some component, and those in which $e$ is an edge of no component. The latter are exactly the $\kk$-covers of $G-e$. If $e$ is an edge of a component of a $\kk$-cover $C$, this component is unique, and it is a copy $F^{(j)}$ of some $F_j$ with $j\ge2$, since $K_1$ has no edges; the remaining components of $C$ form a $(\kk-\mathbf{e}_j)$-cover of $G-F^{(j)}$. Conversely, for each copy $F^{(j)}$ of $F_j$ such that $e$ is an edge of $F^{(j)}$, adding $F^{(j)}$ to a $(\kk-\mathbf{e}_j)$-cover of $G-F^{(j)}$ gives a $\kk$-cover of $G$ in which $e$ is an edge of a component, and the two constructions are inverse to each other. Hence
	\[
	f(G;\kk)=f(G-e;\kk)+\sum_{j=2}^{p}\sum_{F^{(j)}}f(G-F^{(j)};\kk-\mathbf{e}_j),
	\]
	where, for each $j$, the inner sum runs over the copies $F^{(j)}$ of $F_j$ in $G$ such that $e$ is an edge of $F^{(j)}$. The graph $G-F^{(j)}$ has $n-r_j$ vertices, and since $\mathbf{r}\cdot\kk=r_j+\mathbf{r}\cdot(\kk-\mathbf{e}_j)$,
	\[
	w_1^{\,n-\mathbf{r}\cdot\kk}\,\w_2^{\kk}=w_j\;w_1^{\,(n-r_j)-\mathbf{r}\cdot(\kk-\mathbf{e}_j)}\,\w_2^{\kk-\mathbf{e}_j}.
	\]
	Multiplying the identity for $f(G;\kk)$ by $w_1^{\,n-\mathbf{r}\cdot\kk}\,\w_2^{\kk}$ and summing over all $\kk$, \eqref{Split Farrell} gives~\eqref{T3a}.

	(2) Let $e_1,\dots,e_d$ be the edges of $G$ incident with $v$, and put $G_0=G$ and $G_i=G_{i-1}-e_i$ for $i=1,\dots,d$. Applying~\eqref{T3a} to the graph $G_{i-1}$ and its edge $e_i$, for $i=1,\dots,d$ successively, we obtain
	\[
	\F(G;\w)=\F(G_d;\w)+\sum_{j=2}^{p}w_j\sum_{i=1}^{d}\sum_{F_i^{(j)}}\F\big(G_{i-1}-F_i^{(j)};\w\big),
	\]
	where the innermost sum runs over the copies $F_i^{(j)}$ of $F_j$ in $G_{i-1}$ such that $e_i$ is an edge of $F_i^{(j)}$.

	The graph $G_d$ is the disjoint union of $G-v$ and the isolated vertex $v$, so $\F(G_d;\w)=w_1\F(G-v;\w)$ by multiplicativity (item~2 above).

	Next, let $F^{(j)}$ be a copy of $F_j$ in $G$, with $j\ge2$, such that $v$ is a vertex of $F^{(j)}$. Since $F^{(j)}$ is connected and has at least two vertices, some edge incident with $v$ is an edge of $F^{(j)}$. If $i$ is the smallest index such that $e_i$ is an edge of $F^{(j)}$, then $F^{(j)}$ is a subgraph of $G_{i-1}$ having $e_i$ as an edge, and $i$ is the only index with this property. Conversely, every copy $F_i^{(j)}$ in the sum has $v$ as a vertex, because $e_i$ is incident with $v$. Hence each copy $F^{(j)}$ of $F_j$ in $G$ such that $v$ is a vertex of $F^{(j)}$ occurs in exactly one term of the sum above.

	Finally, since $v$ is a vertex of $F^{(j)}$, deleting the vertices of $F^{(j)}$ also deletes all the edges $e_1,\dots,e_d$, so $G_{i-1}-F^{(j)}=G-F^{(j)}$. Substituting these facts in the identity above gives~\eqref{T3b}.
\end{proof}

\begin{theorem}[Farrell \cite{Far2-79}]\label{T4}
	For every graph $G$ and every $j=1,\dots,p$,
	\[
	\frac{\partial\F(G;\w)}{\partial w_j}=\sum_{F^{(j)}}\F(G-F^{(j)};\w),
	\]
	where the sum runs over all copies $F^{(j)}$ of $F_j$ in $G$. In particular, since the copies of $F_1=K_1$ are the vertices of $G$,
	\[
	\frac{\partial\F(G;\w)}{\partial w_1}=\sum_{v\in V(G)}\F(G-v;\w).
	\]
\end{theorem}

\begin{proof}
	We compare coefficients in~\eqref{Split Farrell}, using the convention $f(H;\kk')=0$ if some entry of $\kk'$ is negative. Fix $j$ and a tuple $\kk$, put $k_1=n-\mathbf{r}\cdot\kk$, and let $\kk'=\kk$ if $j=1$ and $\kk'=\kk-\mathbf{e}_j$ if $j\ge2$; thus $\kk'$ describes what remains of a $\kk$-cover after removing one component isomorphic to $F_j$. The term of $\partial\F(G;\w)/\partial w_j$ corresponding to $\kk$ is
	\[
	k_jf(G;\kk)\,w_1^{\,(n-r_j)-\mathbf{r}\cdot\kk'}\,\w_2^{\kk'},
	\]
	since for $j=1$ the exponent of $w_1$ drops from $k_1$ to $k_1-1=(n-1)-\mathbf{r}\cdot\kk$, and for $j\ge2$ it is $n-\mathbf{r}\cdot\kk=(n-r_j)-\mathbf{r}\cdot(\kk-\mathbf{e}_j)$. The graph $G-F^{(j)}$ has $n-r_j$ vertices, so the coefficient of the same monomial in $\sum_{F^{(j)}}\F(G-F^{(j)};\w)$ is $\sum_{F^{(j)}}f(G-F^{(j)};\kk')$.

	We count in two ways the pairs $(C,F^{(j)})$ formed by a $\kk$-cover $C$ of $G$ and a component $F^{(j)}$ of $C$ isomorphic to $F_j$; for $j=1$ these components are the isolated vertices of $C$. Each $\kk$-cover has exactly $k_j$ such components, so there are $k_jf(G;\kk)$ pairs. Conversely, removing the component $F^{(j)}$ from $C$ gives a $\kk'$-cover of $G-F^{(j)}$, and for every copy $F^{(j)}$ of $F_j$ in $G$, every $\kk'$-cover of $G-F^{(j)}$ is obtained in this way from exactly one pair, namely by adding $F^{(j)}$ as a component; hence there are $\sum_{F^{(j)}}f(G-F^{(j)};\kk')$ pairs. Therefore the coefficients of like terms are equal, for every $j$.
\end{proof}

\begin{theorem}\label{thm:euler}
	Let $G$ be a graph with $n$ vertices and $m$ edges. Then
	\begin{enumerate}
		\item $\displaystyle n\,\F(G;\w)=\sum_{j=1}^{p}r_jw_j\frac{\partial\F(G;\w)}{\partial w_j}$;
		\item $\displaystyle m\,\F(G;\w)=\sum_{e\in E(G)}\F(G-e;\w)+\sum_{j=2}^{p}m_jw_j\frac{\partial\F(G;\w)}{\partial w_j}$.
	\end{enumerate}
\end{theorem}

\begin{proof}
	(1) Let $v_1,\dots,v_n$ be the vertices of $G$. Applying~\eqref{T3b} to each vertex $v_i$ and adding the $n$ identities,
	\begin{align*}
	n\,\F(G;\w)
	&=\sum_{i=1}^{n}w_1\F(G-v_i;\w)+\sum_{i=1}^{n}\sum_{j=2}^{p}w_j\sum_{F_i^{(j)}}\F(G-F_i^{(j)};\w)\\
	&=w_1\sum_{i=1}^{n}\F(G-v_i;\w)+\sum_{j=2}^{p}w_j\sum_{i=1}^{n}\sum_{F_i^{(j)}}\F(G-F_i^{(j)};\w),
	\end{align*}
	where the innermost sum runs over the copies $F_i^{(j)}$ of $F_j$ in $G$ such that $v_i$ is a vertex of $F_i^{(j)}$. For each $j=2,\dots,p$, every copy $F^{(j)}$ of $F_j$ in $G$ has exactly $r_j$ vertices, so it occurs in the double sum over $i$ and $F_i^{(j)}$ exactly $r_j$ times, once for each of its vertices. Hence
	\[
	\sum_{i=1}^{n}\sum_{F_i^{(j)}}\F(G-F_i^{(j)};\w)=r_j\sum_{F^{(j)}}\F(G-F^{(j)};\w),
	\]
	where the sum on the right runs over all copies $F^{(j)}$ of $F_j$ in $G$. Since $r_1=1$, Theorem~\ref{T4} gives the first part.

	(2) Applying~\eqref{T3a} to each edge $e$ of $G$ and adding the $m$ identities,
	\[
	m\,\F(G;\w)=\sum_{e}\F(G-e;\w)+\sum_{j=2}^{p}w_j\sum_{e}\sum_{F_e^{(j)}}\F(G-F_e^{(j)};\w),
	\]
	where the innermost sum runs over the copies $F_e^{(j)}$ of $F_j$ in $G$ such that $e$ is an edge of $F_e^{(j)}$. Every copy $F^{(j)}$ of $F_j$ in $G$ has exactly $m_j$ edges, so it occurs in the double sum over $e$ and $F_e^{(j)}$ exactly $m_j$ times, once for each of its edges. Hence
	\[
	\sum_{e}\sum_{F_e^{(j)}}\F(G-F_e^{(j)};\w)=m_j\sum_{F^{(j)}}\F(G-F^{(j)};\w),
	\]
	and Theorem~\ref{T4} gives the second part.
\end{proof}

Part~(1) is also Euler's identity for the weighted-homogeneous polynomial~\eqref{eq:homog}: it follows by differentiating~\eqref{eq:homog} with respect to $\lambda$ and setting $\lambda=1$.

For the matching polynomial, Theorem~\ref{T3}(2) and Theorem~\ref{T4} read
\begin{equation}\label{eq:Mrec}
	M(G;\w)=w_1M(G-v;\w)+w_2\sum_{u\sim v}M(G-v-u;\w),\qquad
	\frac{\partial M(G;\w)}{\partial w_1}=\sum_{v}M(G-v;\w),
\end{equation}
where $u\sim v$ means that $u$ is adjacent to $v$.

\begin{corollary}\label{cor:euler-M}
	Let $G$ be a graph with $n$ vertices and $m$ edges. Then
	\[
	n\,M(G;\w)=w_1\frac{\partial M(G;\w)}{\partial w_1}+2w_2\frac{\partial M(G;\w)}{\partial w_2}
	\]
	and
	\[
	m\,M(G;\w)=\sum_{e\in E(G)}M(G-e;\w)+w_2\frac{\partial M(G;\w)}{\partial w_2}.
	\]
\end{corollary}

\begin{proof}
	Apply Theorem~\ref{thm:euler} to the family $\{K_1,K_2\}$, for which $r_1=1$, $r_2=2$ and $m_2=1$.
\end{proof}

\section{The matching polynomial and the path tree}\label{sec:pathtree}

For a vertex $v$ of a graph $G$, the \emph{path tree} $T_v(G)$ is the tree whose vertices are the paths of $G$ that start at $v$ and do not repeat vertices, two paths being adjacent if one extends the other by one vertex \cite{Godsil1981}. Its root is the trivial path $v$. The graph $G$ is not assumed to be connected; this is needed below, because $G-v$ may be disconnected even when $G$ is connected. Only the component $G_v$ of $G$ containing $v$ matters, since every path starting at $v$ lies in $G_v$, so $T_v(G)=T_v(G_v)$. The path tree can be described recursively: if $G_v$ is a tree, then $T_v(G)\cong G_v$; in general, $T_v(G)$ consists of the root $v$ joined to the roots of the trees $T_u(G-v)$, one for each neighbour $u$ of $v$. In particular,
\begin{equation}\label{eq:pt_decomp}
	T_v(G)-v=\bigsqcup_{u\sim v}T_u(G-v),
\end{equation}
where the root of $T_u(G-v)$ is the vertex of $T_v(G)$ corresponding to the path $vu$.

Godsil proved that the acyclic polynomial of a connected graph divides that of its path tree \cite{Godsil1981}. Lemma~\ref{L6} and Theorem~\ref{thm:divides} below are due to him in the univariate case; we state them in bivariate form for consistency with the rest of the paper. By Remark~\ref{rem:equiv}, the bivariate statements are equivalent to the univariate ones. We include the proofs, which follow Godsil's argument, to keep the paper self-contained and because the connectedness hypothesis plays an explicit role in the inductive step (Remark~\ref{rem:connected}).

\begin{lemma}[Godsil \cite{Godsil1981}]\label{L6}
	For every graph $G$ and every vertex $v$ of $G$,
	\begin{equation}\label{path}
		\frac{M(G;\w)}{M(G-v;\w)}=\frac{M(T_v(G);\w)}{M(T_v(G)-v;\w)}.
	\end{equation}
\end{lemma}

All denominators are non-zero, since every matching polynomial contains the monomial $w_1^{n}$.

\begin{proof}
	We use induction on $n=|V(G)|$. If $n=1$, then $G=T_v(G)=K_1$ and both sides of~\eqref{path} equal $w_1$. The inductive step below does not require $G$ to be connected.

	By~\eqref{eq:Mrec},
	\begin{equation}\label{eq:L6a}
		\frac{M(G;\w)}{M(G-v;\w)}=w_1+w_2\sum_{u\sim v}\frac{M(G-v-u;\w)}{M(G-v;\w)}.
	\end{equation}
	For each neighbour $u$ of $v$, the induction hypothesis applied to the graph $G-v$ and its vertex $u$ gives
	\[
	\frac{M(G-v-u;\w)}{M(G-v;\w)}=\frac{M(T_u(G-v)-u;\w)}{M(T_u(G-v);\w)}.
	\]
	Let $T=T_v(G)$ and, for $u\sim v$, let $vu$ denote the root of $T_u(G-v)$ inside $T$. By~\eqref{eq:pt_decomp} and multiplicativity,
	\begin{align*}
	M(T-v;\w)&=\prod_{x\sim v}M(T_x(G-v);\w),\\
	M(T-v-vu;\w)&=M(T_u(G-v)-u;\w)\prod_{x\sim v,\,x\neq u}M(T_x(G-v);\w),
	\end{align*}
	hence
	\[
	\frac{M(T_u(G-v)-u;\w)}{M(T_u(G-v);\w)}=\frac{M(T-v-vu;\w)}{M(T-v;\w)}.
	\]
	Substituting in~\eqref{eq:L6a}, and using~\eqref{eq:Mrec} for the tree $T$ at its root $v$, whose neighbours are the vertices $vu$,
	\[
	\frac{M(G;\w)}{M(G-v;\w)}=\frac{w_1M(T-v;\w)+w_2\sum_{u\sim v}M(T-v-vu;\w)}{M(T-v;\w)}=\frac{M(T;\w)}{M(T-v;\w)}. \qedhere
	\]
\end{proof}

\begin{theorem}[Godsil \cite{Godsil1981}]\label{thm:divides}
	If $G$ is a connected graph and $v$ is a vertex of $G$, then $M(G;\w)$ divides $M(T_v(G);\w)$ in $\mathbb{Z}[w_1,w_2]$.
\end{theorem}

\begin{proof}
	We use induction on the number of vertices. If $G$ is a tree, then $M(G;\w)=M(T_v(G);\w)$; this covers all graphs with at most $2$ vertices. By Lemma~\ref{L6},
	\begin{equation}\label{eq:quot}
		M(T_v(G);\w)\,M(G-v;\w)=M(G;\w)\,M(T_v(G)-v;\w),
	\end{equation}
	so it suffices to prove that $M(G-v;\w)$ divides $M(T_v(G)-v;\w)$: then $M(T_v(G);\w)=M(G;\w)\cdot Q$ with $Q=M(T_v(G)-v;\w)/M(G-v;\w)\in\mathbb{Z}[w_1,w_2]$.

	Let $H_1,\dots,H_s$ be the components of $G-v$. Since $G$ is connected, each $H_i$ contains a neighbour $u_i$ of $v$. Each $H_i$ is connected and has fewer vertices than $G$, so by the induction hypothesis $M(H_i;\w)$ divides $M(T_{u_i}(H_i);\w)=M(T_{u_i}(G-v);\w)$. Using multiplicativity and~\eqref{eq:pt_decomp},
	\[
	M(G-v;\w)=\prod_{i=1}^{s}M(H_i;\w)\quad\text{divides}\quad\prod_{i=1}^{s}M(T_{u_i}(G-v);\w),
	\]
	which in turn divides $\prod_{u\sim v}M(T_u(G-v);\w)=M(T_v(G)-v;\w)$, because the $u_i$ are distinct neighbours of $v$.
\end{proof}

\begin{remark}\label{rem:connected}
	The hypothesis that $G$ is connected cannot be dropped, although Lemma~\ref{L6} holds for all graphs. For $G=K_1\sqcup K_2$ and $v$ the isolated vertex, $T_v(G)=K_1$, so $M(T_v(G);\w)=w_1$, which is not divisible by $M(G;\w)=w_1(w_1^2+w_2)$. For a disconnected graph one has instead that $M(G;\w)$ divides the product $\prod_{i}M(T_{v_i}(G);\w)$, where $v_i$ is any vertex of the $i$-th component.
\end{remark}

\begin{remark}[Univariate and bivariate versions]\label{rem:equiv}
	Let $\mu(G,x)=M_G(x)=\sum_k(-1)^kp(G,k)\,x^{n-2k}$ and let $t$ be an indeterminate with $t^2=-w_2$. Then
	\[
	M(G;w_1,w_2)=\sum_k p(G,k)\,w_1^{n-2k}(-t^2)^k=t^{\,n}\,\mu\!\left(G,\frac{w_1}{t}\right).
	\]
	Since $G$ and $T_v(G)$ both lose exactly one vertex when $v$ is deleted, the same factor $t$ appears on both sides of~\eqref{path}. Hence Lemma~\ref{L6} follows from its univariate version by the substitution $x=w_1/t$, and conversely the univariate version follows by setting $w_2=-1$, since $M(G;x,-1)=\mu(G,x)$.

	The same holds for divisibility. If $M(G;\w)$ divides $M(T_v(G);\w)$ in $\mathbb{Z}[w_1,w_2]$, setting $w_2=-1$ shows that $\mu(G,x)$ divides $\mu(T_v(G),x)$ in $\mathbb{Z}[x]$. Conversely, let $N=|V(T_v(G))|$ and suppose that $\mu(T_v(G),x)=\mu(G,x)\,q(x)$ with $q\in\mathbb{Z}[x]$. Since $\mu(G,-x)=(-1)^n\mu(G,x)$ and $\mu(T_v(G),-x)=(-1)^N\mu(T_v(G),x)$, the quotient satisfies $q(-x)=(-1)^{N-n}q(x)$, so $q(x)=\sum_i q_i\,x^{N-n-2i}$. Then
	\[
	t^{\,N-n}q\!\left(\frac{w_1}{t}\right)=\sum_i q_i\,w_1^{N-n-2i}\,t^{2i}=\sum_i q_i\,(-1)^i\,w_1^{N-n-2i}\,w_2^{\,i}\in\mathbb{Z}[w_1,w_2],
	\]
	and multiplying $\mu(T_v(G),w_1/t)=\mu(G,w_1/t)\,q(w_1/t)$ by $t^N$ gives $M(T_v(G);\w)=M(G;\w)\cdot t^{N-n}q(w_1/t)$. Therefore Theorem~\ref{thm:divides} is equivalent to Godsil's univariate theorem. A genuinely new phenomenon can only be expected for $\F$-polynomials in three or more variables, where weighted homogeneity reduces the number of variables only by one.
\end{remark}

\begin{example}[A path tree]\label{ex:pathtree}
	Let $G$ have vertices $u,v,w,x$ and edges $uv$, $uw$, $vw$, $wx$ (a triangle with a pendant vertex). The path tree $T=T_v(G)$ has vertices
	\[
	v,\ vu,\ vw,\ vuw,\ vwu,\ vwx,\ vuwx
	\]
	and edges $\{v,vu\}$, $\{v,vw\}$, $\{vu,vuw\}$, $\{vw,vwu\}$, $\{vw,vwx\}$, $\{vuw,vuwx\}$. The graph $G-v$ is the path $u\,w\,x$, and $T-v$ is the disjoint union of the paths $vu\,vuw\,vuwx$ and $vwu\,vw\,vwx$. Counting matchings directly,
	\begin{align*}
		M(G;\w)&=w_1^4+4w_1^2w_2+w_2^2, & M(G-v;\w)&=w_1^3+2w_1w_2,\\
		M(T;\w)&=w_1^7+6w_1^5w_2+9w_1^3w_2^2+2w_1w_2^3, & M(T-v;\w)&=(w_1^3+2w_1w_2)^2,
	\end{align*}
	and indeed $M(T;\w)=M(G;\w)\,(w_1^3+2w_1w_2)$, in accordance with~\eqref{eq:quot}. In particular, the roots of the acyclic polynomial $M_G(x)=M(G;x,-1)=x^4-4x^2+1$, given by $x^2=2\pm\sqrt3$, are real and are also roots of $M_T(x)$; see Corollary~\ref{cor:HL}.
\end{example}

\section{Matching polynomials and determinants}\label{sec:det}

A \emph{labelling} of a graph $G$ with $n$ vertices is a bijection $\lambda:V(G)\to\{1,\dots,n\}$; we write $v_i=\lambda^{-1}(i)$ and call $(G,\lambda)$ a \emph{labelled graph}. A labelling induces an acyclic orientation of $G$, each edge being oriented from its smaller to its larger label; conversely, every acyclic orientation of $G$ is induced by some labelling (any topological order of it). Thus labellings of $G$ correspond to its acyclic orientations, with several labellings inducing the same orientation. If $H$ is an induced subgraph of $G$, we label it by the restriction of $\lambda$; only the relative order of the labels will matter.

Farrell, Wahid and Scherer studied the relation between the matching polynomial and determinants of matrices associated with labelled graphs \cite{FW95, Wa, Sch}. Wahid showed that the determinant of the matching matrix defined below gives the matching polynomial for graphs without even cycles \cite{Wa}, and Scherer discussed determinants of modified matching matrices and gave a recursive algorithm, based on these determinants, to compute the matching polynomial of any graph \cite{Sch}. Let $s$ be an indeterminate with $s^2=w_2$. The \emph{matching matrix} of $(G,\lambda)$ is the $n\times n$ matrix $A(G,\lambda,\w)=(a_{ij})$ with
\begin{equation}\label{eq:A}
a_{ij}=\begin{cases}
	w_1 & \text{if } i=j,\\
	s & \text{if } \{v_i,v_j\}\in E(G) \text{ and } i<j,\\
	-s & \text{if } \{v_i,v_j\}\in E(G) \text{ and } i>j,\\
	0 & \text{otherwise.}
\end{cases}
\end{equation}
The \emph{skew-adjacency matrix} $B(G,\lambda)=(b_{ij})$ has $b_{ij}=1$ if $\{v_i,v_j\}\in E(G)$ and $i<j$, $b_{ij}=-1$ if $\{v_i,v_j\}\in E(G)$ and $i>j$, and $b_{ij}=0$ otherwise. Thus $A(G,\lambda,\w)=w_1I_n+s\,B(G,\lambda)$, and $B(G,\lambda)$ is the skew-adjacency matrix of the orientation induced by $\lambda$. We write $C_{B(G,\lambda)}(x)=\det(xI_n-B(G,\lambda))$ for its characteristic polynomial, which is multiplicative over disjoint unions.

\begin{lemma}\label{L8}
	Let $(G,\lambda)$ be a labelled graph with $n$ vertices. Then $\det A(G,\lambda,\w)$ is a polynomial in $w_1$ and $w_2=s^2$, and
	\[
	\det A(G,\lambda,\w)=(-s)^{n}\,C_{B(G,\lambda)}\!\left(-\frac{w_1}{s}\right)=s^{n}\,C_{B(G,\lambda)}\!\left(\frac{w_1}{s}\right).
	\]
\end{lemma}

\begin{proof}
	Write $B=B(G,\lambda)$. Then
	\[
	\det A(G,\lambda,\w)=\det\Big(-s\Big(-\frac{w_1}{s}I_n-B\Big)\Big)=(-s)^{n}\,C_{B}\!\left(-\frac{w_1}{s}\right).
	\]
	Since $B$ is skew-symmetric, $\det(xI_n+B)=\det\big((xI_n+B)^{\top}\big)=\det(xI_n-B)$, that is, $C_B(-x)=(-1)^nC_B(x)$; this gives the second expression. Finally, the coefficient of $x^{n-k}$ in $C_B(x)$ is, up to sign, the sum of the principal $k\times k$ minors of $B$, and these vanish for odd $k$ by Lemma~\ref{L10} below. Hence $C_B(x)$ contains only powers $x^{n-2j}$, and $s^nC_B(w_1/s)=\sum_j c_j\,w_1^{n-2j}s^{2j}$ involves only even powers of $s$, that is, it is a polynomial in $w_1$ and $w_2$.
\end{proof}

\subsection{Elementary subgraphs and permutations}

An \emph{elementary subgraph} of $G$ is a subgraph each of whose components is an edge or a cycle (of length at least $3$); it is \emph{spanning} if it contains all vertices of $G$. For an elementary subgraph $F$ we write $\comp(F)$ for its number of components and $\mathrm{cyc}(F)$ for its number of cycles.

To each permutation $\sigma$ of $V(G)$ (or of $\{1,\dots,n\}$, via $\lambda$) we associate the elementary subgraph $\Phi(\sigma)$ of the complete graph whose vertices are the points moved by $\sigma$ and whose edges are the pairs $\{v,\sigma(v)\}$ with $\sigma(v)\neq v$: a transposition gives an edge and a cycle of length $t\ge3$ gives a $t$-cycle. Two permutations with the same image under $\Phi$ differ only in the direction of their cycles of length at least $3$, so
\begin{equation}\label{eq:fibre}
	|\Phi^{-1}(F)|=2^{\mathrm{cyc}(F)}.
\end{equation}
For $\sigma\in S_n$, let $\invo(\sigma)=|\{i:\sigma(i)<i\}|$ be the number of \emph{order inversions} of $\sigma$; thus $\invo(\sigma)=0$ only for the identity, and $\invo(\tau)=1$ for every transposition $\tau$. In the literature on permutations, the indices $i$ with $\sigma(i)<i$ are called \emph{anti-excedances} \cite{Stanley2012}; $\invo(\sigma)$ should not be confused with the inversion number $\operatorname{inv}(\sigma)$. For an even cycle, the parity of $\invo$ is the classical notion of an evenly or oddly oriented cycle from the theory of Pfaffian orientations \cite{Kasteleyn1963, LovaszPlummer}; see the end of this subsection. For an elementary subgraph $F$ define the \emph{order index}
\[
\mathcal{O}(F)=\sum_{\sigma\in\Phi^{-1}(F)}(-1)^{\invo(\sigma)}.
\]

\begin{lemma}\label{L9}
	Let $\sigma\in S_n$.
	\begin{enumerate}
		\item If $\sigma=\sigma_1\circ\cdots\circ\sigma_l$ is a product of disjoint cycles, then
		$\invo(\sigma)=\sum_{k=1}^{l}\invo(\sigma_k)$.
		\item If $\sigma$ is a cycle of length $t\ge2$, then $\invo(\sigma)+\invo(\sigma^{-1})=t$. Consequently, if $\sigma$ has no fixed points, then $\invo(\sigma)+\invo(\sigma^{-1})=n$.
	\end{enumerate}
\end{lemma}

\begin{proof}
	(1) The condition $\sigma(i)<i$ only concerns the cycle of $\sigma$ containing $i$, and $\sigma(i)=\sigma_k(i)$ for that cycle $\sigma_k$.

	(2) First let $\sigma$ be a cycle of length $t$, regarded as a permutation of $\{1,\dots,n\}$ that fixes the points outside its support $S$, so $|S|=t$. Substituting $j=\sigma^{-1}(i)$,
	\[
	\invo(\sigma^{-1})=|\{i\in S:\sigma^{-1}(i)<i\}|=|\{j\in S:j<\sigma(j)\}|=t-\invo(\sigma),
	\]
	because $\sigma(j)\neq j$ for every $j\in S$. Hence $\invo(\sigma)+\invo(\sigma^{-1})=t$.

	Now suppose that $\sigma$ has no fixed points, and let $\sigma=\sigma_1\circ\cdots\circ\sigma_l$ be its decomposition into disjoint cycles, of lengths $t_1,\dots,t_l$. Then $t_1+\cdots+t_l=n$, and $\sigma^{-1}=\sigma_1^{-1}\circ\cdots\circ\sigma_l^{-1}$ is the decomposition of $\sigma^{-1}$. By~(1) and the case of a cycle,
	\[
	\invo(\sigma^{-1})=\sum_{k=1}^{l}\invo(\sigma_k^{-1})=\sum_{k=1}^{l}\big(t_k-\invo(\sigma_k)\big)=n-\sum_{k=1}^{l}\invo(\sigma_k)=n-\invo(\sigma). \qedhere
	\]
\end{proof}

\begin{lemma}\label{L10}
	Let $(G,\lambda)$ be a labelled graph with $n$ vertices and $B=B(G,\lambda)$. Then $\det B=0$ if $n$ is odd, and
	\[
	\det B=\sum_{F}(-1)^{\comp(F)}\,\mathcal{O}(F)\qquad\text{if $n$ is even},
	\]
	where the sum runs over all spanning elementary subgraphs $F$ of $G$. Moreover, $\mathcal{O}(F)=0$ whenever $F$ has a cycle of odd length, and $\mathcal{O}$ is multiplicative over the components of $F$; an edge component contributes $-1$ and an even cycle $Z$ contributes $\pm2$.
\end{lemma}

\begin{proof}
	By the definition of the determinant,
	\[
	\det B=\sum_{\sigma\in S_n}\sgn(\sigma)\prod_{i=1}^{n}b_{i,\sigma(i)} .
	\]
	Each product $\prod_ib_{i,\sigma(i)}$ is $0$, $1$ or $-1$. It vanishes if $b_{i,\sigma(i)}=0$ for some $i$, that is, if $\sigma$ has a fixed point or if $\{v_i,v_{\sigma(i)}\}$ is not an edge of $G$ for some $i$. Hence the non-vanishing terms correspond to the permutations $\sigma$ without fixed points such that $\Phi(\sigma)$ is a spanning elementary subgraph of $G$, and for them $\prod_ib_{i,\sigma(i)}=(-1)^{\invo(\sigma)}$, since $b_{i,\sigma(i)}=-1$ exactly when $\sigma(i)<i$. For such a $\sigma$, Lemma~\ref{L9}(2) gives
	\[
	\prod_{i=1}^{n}b_{i,\sigma(i)}=(-1)^{\invo(\sigma)}=(-1)^{n-\invo(\sigma^{-1})}=(-1)^{n}\prod_{i=1}^{n}b_{i,\sigma^{-1}(i)},
	\]
	and, since $\sgn(\sigma)=\sgn(\sigma^{-1})$,
	\[
	\sgn(\sigma)\prod_{i=1}^{n}b_{i,\sigma(i)}=(-1)^{n}\,\sgn(\sigma^{-1})\prod_{i=1}^{n}b_{i,\sigma^{-1}(i)} .
	\]

	\emph{$n$ odd.} A permutation of an odd number of points without fixed points has a cycle of odd length $t\ge3$, so $\sigma\neq\sigma^{-1}$. Therefore $\sigma\mapsto\sigma^{-1}$ splits the non-vanishing terms into pairs $\{\sigma,\sigma^{-1}\}$ whose terms are opposite, and $\det B=0$.

	\emph{$n$ even.} Grouping the non-vanishing permutations according to the spanning elementary subgraph $F=\Phi(\sigma)$,
	\[
	\det B=\sum_{F}\sum_{\sigma\in\Phi^{-1}(F)}\sgn(\sigma)(-1)^{\invo(\sigma)} .
	\]
	The sign of a permutation is $(-1)^{\text{number of its cycles of even length}}$. All $\sigma\in\Phi^{-1}(F)$ have the same cycle lengths, namely the numbers of vertices of the components of $F$, so they have the same sign. Write $\comp_e(F)$ and $\comp_o(F)$ for the numbers of components of $F$ with an even and with an odd number of vertices, so that $\comp(F)=\comp_e(F)+\comp_o(F)$. Since $n$ is even, $\comp_o(F)$ is even, and therefore
	\[
	\sgn(\sigma)=(-1)^{\comp_e(F)}=(-1)^{\comp(F)-\comp_o(F)}=(-1)^{\comp(F)}\qquad\text{for every }\sigma\in\Phi^{-1}(F).
	\]
	Hence $\det B=\sum_F(-1)^{\comp(F)}\mathcal{O}(F)$.

	\emph{Odd cycles.} Let $F$ have a component of odd length, and fix one such component. Every $\alpha\in\Phi^{-1}(F)$ can be written as $\alpha=\alpha_1\circ\alpha_2$, where $\alpha_1$ is the cycle of $\alpha$ corresponding to that component and $\alpha_2$ is the product of the other cycles. Put $\beta=\alpha_1^{-1}\circ\alpha_2$. Then $\beta\in\Phi^{-1}(F)$, $\beta\neq\alpha$ because $\alpha_1$ has odd length at least $3$, and the map $\alpha\mapsto\beta$ is an involution of $\Phi^{-1}(F)$. By Lemma~\ref{L9},
	\[
	\invo(\beta)=\invo(\alpha_1^{-1})+\invo(\alpha_2)=|\alpha_1|-\invo(\alpha_1)+\invo(\alpha_2)=|\alpha_1|-2\invo(\alpha_1)+\invo(\alpha),
	\]
	where $|\alpha_1|$ is the length of $\alpha_1$. Since $|\alpha_1|$ is odd, $(-1)^{\invo(\beta)}=-(-1)^{\invo(\alpha)}$. Thus the terms of $\mathcal{O}(F)$ cancel in pairs, and $\mathcal{O}(F)=0$.

	\emph{Multiplicativity.} By Lemma~\ref{L9}(1), $(-1)^{\invo(\sigma)}$ is the product of the contributions of the cycles of $\sigma$, and choosing $\sigma\in\Phi^{-1}(F)$ amounts to choosing a direction for each cycle component of $F$ independently; hence $\mathcal{O}$ is multiplicative over the components of $F$. An edge component corresponds to a transposition, whose contribution is $(-1)^1=-1$. For a cycle component $Z$ of even length $t$, the two directions $\zeta$ and $\zeta^{-1}$ satisfy $\invo(\zeta^{-1})=t-\invo(\zeta)\equiv\invo(\zeta)\pmod2$ by Lemma~\ref{L9}(2), so $\mathcal{O}(Z)=2(-1)^{\invo(Z)}$, where $\invo(Z)$ denotes this common parity.
\end{proof}

For a family $C$ of pairwise vertex-disjoint even cycles of $G$ we write $V(C)$ for its set of vertices, $\comp(C)$ for its number of cycles, and $\invo(C)=\sum_{Z\in C}\invo(Z)$, which is well defined modulo $2$. Thus $\mathcal{O}(C)=(-1)^{\invo(C)}2^{\comp(C)}$ by Lemma~\ref{L10}. Note that $(-1)^{\invo(Z)}=(-1)^{b(Z)}$, where $b(Z)$ is the number of edges of $Z$ traversed against the orientation induced by $\lambda$ when going around $Z$ in either direction. If $f(Z)=|Z|-b(Z)$ is the number of edges traversed along the orientation, then $f(Z)\equiv b(Z)\pmod 2$ because $|Z|$ is even. Hence $\invo(Z)$ is even if and only if $Z$ is \emph{evenly oriented} in the sense of Hou and Lei \cite{HouLei2011}, that is, $f(Z)$ is even.

\subsection{The main identity}

\begin{theorem}\label{thm:det}
	Let $(G,\lambda)$ be a labelled graph. Then
	\begin{equation}\label{eq:det}
		\det A(G,\lambda,\w)=M(G;\w)+\sum_{C}(-1)^{\invo(C)}(-2)^{\comp(C)}\,w_2^{|V(C)|/2}\,M(G-C;\w),
	\end{equation}
	where the sum runs over all non-empty families $C$ of pairwise vertex-disjoint cycles of even length in $G$, and $G-C$ is the subgraph induced by $V(G)\setminus V(C)$. The cycles of $C$ may cover all the vertices of $G$; in that case $M(G-C;\w)=1$.
\end{theorem}

\begin{proof}
	Write $B=B(G,\lambda)$ and $C_B(x)=\det(xI_n-B)=\sum_{i=0}^{n}(-1)^ic_i\,x^{n-i}$. Choosing $n-i$ diagonal entries $x$ and expanding, the coefficient $c_i$ is the sum of the principal $i\times i$ minors of $B$:
	\[
	c_i=\sum_{|U|=i}\det B[U],
	\]
	where $U$ runs over the $i$-subsets of $V(G)$ and $B[U]=B(G[U],\lambda)$ is the skew-adjacency matrix of the induced subgraph $G[U]$. By Lemma~\ref{L10}, $c_i=0$ if $i$ is odd, and if $i$ is even,
	\[
	c_i=\sum_{|U|=i}\ \sum_{F}(-1)^{\comp(F)}\mathcal{O}(F),
	\]
	where $F$ runs over the spanning elementary subgraphs of $G[U]$. Every elementary subgraph $F$ of $G$ with $i$ vertices is a spanning elementary subgraph of exactly one induced subgraph with $i$ vertices, namely $G[V(F)]$. Hence
	\[
	C_B(x)=\sum_{j=0}^{\lfloor n/2\rfloor}\Big(\sum_{F}(-1)^{\comp(F)}\mathcal{O}(F)\Big)x^{n-2j},
	\]
	where $F$ now runs over the elementary subgraphs of $G$ with $2j$ vertices; by Lemma~\ref{L10}, only those without odd cycles contribute.

	Such an $F$ splits uniquely as $F=E\sqcup C$, where $C$ is the family of its cycles, all of even length (possibly empty), and $E$ is the set of its edge components, a matching. Then $\comp(F)=\comp(E)+\comp(C)$, and by Lemma~\ref{L10} each edge component contributes $-1$ to $\mathcal{O}(F)$, so $\mathcal{O}(F)=(-1)^{\comp(E)}\mathcal{O}(C)$. Therefore
	\[
	(-1)^{\comp(F)}\mathcal{O}(F)=(-1)^{\comp(C)+2\comp(E)}\mathcal{O}(C)=(-1)^{\comp(C)}\mathcal{O}(C).
	\]
	Conversely, for a fixed family $C$ of disjoint even cycles, $E$ runs over all the matchings of $G-C$, and $2j=|V(C)|+2|E|$. Grouping the terms according to $C$ and to $k=|E|$,
	\[
	C_B(x)=\sum_{C}(-1)^{\comp(C)}\mathcal{O}(C)\sum_{k\ge0}p(G-C,k)\,x^{\,n-|V(C)|-2k},
	\]
	where $C$ runs over all families of disjoint even cycles of $G$, including the empty family.

	Now, by Lemma~\ref{L8}, $\det A(G,\lambda,\w)=(-s)^nC_B(-w_1/s)$. For $q=n-|V(C)|-2k$ we have $n+q\equiv|V(C)|\equiv0\pmod2$ and $n-q=|V(C)|+2k$, so
	\[
	(-s)^n\Big(-\frac{w_1}{s}\Big)^{q}=(-1)^{n+q}\,s^{\,n-q}\,w_1^{q}=w_1^{\,n-|V(C)|-2k}\,w_2^{\,|V(C)|/2+k}.
	\]
	Hence
	\begin{align*}
	\det A(G,\lambda,\w)&=\sum_{C}(-1)^{\comp(C)}\mathcal{O}(C)\,w_2^{|V(C)|/2}\sum_{k\ge0}p(G-C,k)\,w_1^{(n-|V(C)|)-2k}w_2^{k}\\
	&=\sum_{C}(-1)^{\comp(C)}\mathcal{O}(C)\,w_2^{|V(C)|/2}M(G-C;\w).
	\end{align*}
	The term $C=\emptyset$ is $M(G;\w)$, and for $C\neq\emptyset$,
	\[
	(-1)^{\comp(C)}\mathcal{O}(C)=(-1)^{\comp(C)}(-1)^{\invo(C)}2^{\comp(C)}=(-1)^{\invo(C)}(-2)^{\comp(C)}.
	\] This proves~\eqref{eq:det}.
\end{proof}

\begin{corollary}\label{Alg}
	Let $(G,\lambda)$ be a labelled graph. Then
	\begin{equation}\label{eq:inverse}
		M(G;\w)=\det A(G,\lambda,\w)+\sum_{C}(-1)^{\invo(C)}2^{\comp(C)}\,w_2^{|V(C)|/2}\det A(G-C,\lambda,\w),
	\end{equation}
	where the sum runs over all non-empty families $C$ of pairwise vertex-disjoint even cycles of $G$, and $G - C$ carries the restriction of $\lambda$.
\end{corollary}

\begin{proof}
	For a family $C$ of disjoint even cycles put $\phi(C)=(-1)^{\invo(C)}(-2)^{\comp(C)}$ and $\psi(C)=(-1)^{\invo(C)}2^{\comp(C)}$, with $\phi(\emptyset)=\psi(\emptyset)=1$. Since $\invo$ is additive and only depends on the relative order of labels, the even cycles of $G-C$ are exactly the even cycles of $G$ disjoint from $V(C)$, with the same values of $\invo$. Applying~\eqref{eq:det} to each $G-C$, the right-hand side of~\eqref{eq:inverse} becomes
	\begin{align*}
	&\sum_{C}\psi(C)w_2^{|V(C)|/2}\sum_{C'}\phi(C')w_2^{|V(C')|/2}M(G-C-C';\w)\\
	&\qquad=\sum_{K}w_2^{|V(K)|/2}M(G-K;\w)\sum_{C\sqcup C'=K}\psi(C)\phi(C'),
	\end{align*}
	where $K$ runs over the families of disjoint even cycles and $C\sqcup C'=K$ over the ways of splitting $K$ into two subfamilies. The inner sum factors over the cycles $Z\in K$:
	\[
	\sum_{C\sqcup C'=K}\psi(C)\phi(C')=\prod_{Z\in K}(-1)^{\invo(Z)}\big(2+(-2)\big),
	\]
	which is $0$ if $K\neq\emptyset$ and $1$ if $K=\emptyset$. Hence the right-hand side equals $M(G;\w)$. This is a Möbius inversion over the Boolean lattice of subfamilies of $K$.
\end{proof}

\begin{remark}[Comparison with Wahid's work]\label{rem:wahid}
	Wahid \cite{Wa} shows that an even cycle $C$ satisfies $\det A(C,\lambda,\w)=M(C;\w)\pm2w_2^{|V(C)|/2}$ and obtains by inclusion--exclusion an expression of the same shape as~\eqref{eq:inverse} (his Theorem~4), with the signs left undetermined. Here the signs are controlled through order inversions, which gives Theorem~\ref{thm:det} and Corollary~\ref{Alg} with explicit signs. For graphs with few even cycles, Yan, Yeh and Zhang \cite[Corollaries~12 and~13, Remark~14]{YanYehZhang2005} expressed the matching polynomial through characteristic polynomials of skew-adjacency matrices of the subgraphs obtained by deleting one edge of each even cycle, using the recurrence $M(G)=M(G-e)+w_2M(G-u-v)$; see also \cite[Theorem~3.6]{GongXu2012}. Wahid also announces, without proof, a characterization of the graphs without even cycles; see Theorem~\ref{thm:converse} and \cite{Cavers2012}. We have not been able to consult \cite{FW95}.
\end{remark}

\begin{corollary}[{cf.\ Wahid \cite{Wa}; Yan, Yeh and Zhang \cite[Theorem~8]{YanYehZhang2005}; Gong and Xu \cite[Corollary~3.5]{GongXu2012}; Cavers et al.\ \cite{Cavers2012}}]\label{cor:noeven}
	If $G$ has no cycles of even length (in particular, if $G$ is a forest), then $M(G;\w)=\det A(G,\lambda,\w)$ for every labelling $\lambda$; in particular, $\det A(G,\lambda,\w)$ does not depend on $\lambda$.
\end{corollary}

\begin{proof}
	The sums in~\eqref{eq:det} and~\eqref{eq:inverse} are empty.
\end{proof}

\begin{figure}[ht]
	\centering
	\begin{tikzpicture}[>={Stealth[length=2.2mm]},
		v/.style={circle,draw,fill=white,inner sep=1.2pt,minimum size=5mm,font=\small},
		e/.style={semithick},
		g/.style={gray!45,thin}]
		\begin{scope}
			\node[v] (1) at (0,0) {$1$}; \node[v] (2) at (2,0) {$2$};
			\node[v] (3) at (2,2) {$3$}; \node[v] (4) at (0,2) {$4$};
			\draw[e] (1)--(2); \draw[e] (2)--(3); \draw[e] (3)--(4);
			\draw[e] (1)--(4); \draw[e] (1)--(3); \draw[e] (2)--(4);
			\node[font=\small] at (1,-0.8) {$K_4$};
		\end{scope}
		\begin{scope}[xshift=3.6cm]
			\node[v] (1) at (0,0) {$1$}; \node[v] (2) at (2,0) {$2$};
			\node[v] (3) at (2,2) {$3$}; \node[v] (4) at (0,2) {$4$};
			\draw[g] (1)--(3); \draw[g] (2)--(4);
			\draw[e] (1)--(2); \draw[e] (2)--(3); \draw[e] (3)--(4); \draw[e] (1)--(4);
			\node[align=center,font=\small] at (1,-0.95) {$Z_1=1\,2\,3\,4$\\ $\invo=1$};
		\end{scope}
		\begin{scope}[xshift=7.2cm]
			\node[v] (1) at (0,0) {$1$}; \node[v] (2) at (2,0) {$2$};
			\node[v] (3) at (2,2) {$3$}; \node[v] (4) at (0,2) {$4$};
			\draw[g] (2)--(3); \draw[g] (1)--(4);
			\draw[e] (1)--(2); \draw[e] (2)--(4); \draw[e] (3)--(4); \draw[e] (1)--(3);
			\node[align=center,font=\small] at (1,-0.95) {$Z_2=1\,2\,4\,3$\\ $\invo=2$};
		\end{scope}
		\begin{scope}[xshift=10.8cm]
			\node[v] (1) at (0,0) {$1$}; \node[v] (2) at (2,0) {$2$};
			\node[v] (3) at (2,2) {$3$}; \node[v] (4) at (0,2) {$4$};
			\draw[g] (1)--(2); \draw[g] (3)--(4);
			\draw[e] (1)--(3); \draw[e] (2)--(3); \draw[e] (2)--(4); \draw[e] (1)--(4);
			\node[align=center,font=\small] at (1,-0.95) {$Z_3=1\,3\,2\,4$\\ $\invo=2$};
		\end{scope}
	\end{tikzpicture}
	\caption{The complete graph $K_4$ with a labelling, and its three $4$-cycles (the remaining edges in grey). Every labelling of $K_4$ gives this picture up to renaming the vertices.}
	\label{fig:K4}
\end{figure}
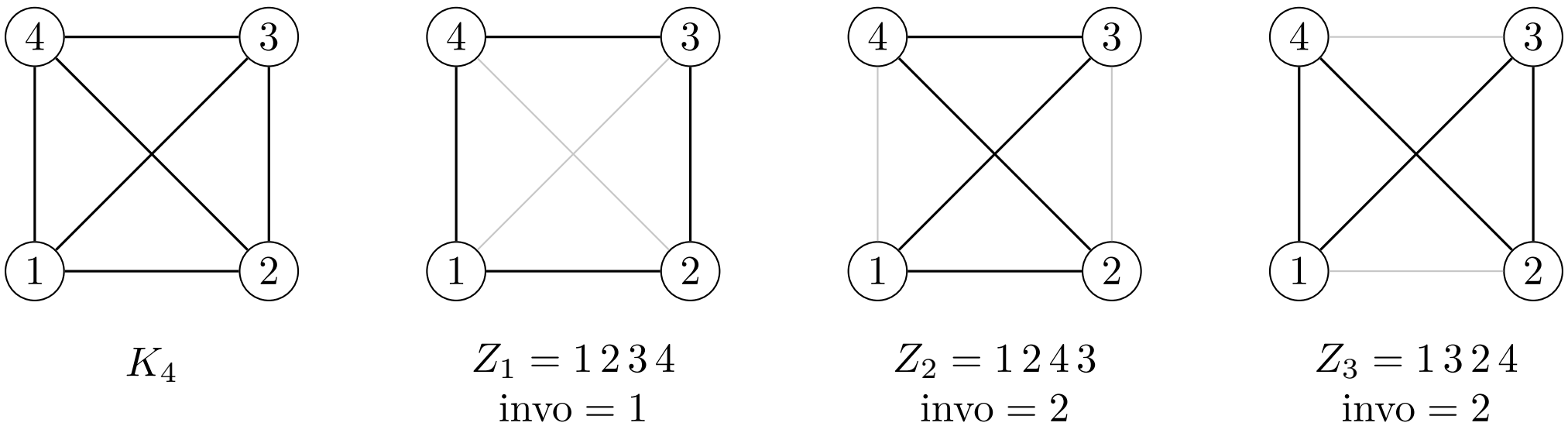

\begin{example}[The complete graph $K_4$]\label{ex:K4}
	The converse of the last statement of Corollary~\ref{cor:noeven} is false. In $K_4$ all pairs of vertices are adjacent, so every labelling gives the same matching matrix, with $s$ above and $-s$ below the diagonal; hence $\det A(K_4,\lambda,\w)$ does not depend on $\lambda$, although $K_4$ has even cycles. Its three $4$-cycles are shown in Figure~\ref{fig:K4}. Going around each cycle starting at $1$, the number of steps that decrease the label is $\invo(Z_1)=1$, $\invo(Z_2)=2$ and $\invo(Z_3)=2$. By Theorem~\ref{thm:det},
	\[
	\det A(K_4,\lambda,\w)=M(K_4;\w)+(-2)\big((-1)^1+(-1)^2+(-1)^2\big)w_2^2=M(K_4;\w)-2w_2^2,
	\]
	that is,
	\[
	\det A(K_4,\lambda,\w)=w_1^4+6w_1^2w_2+w_2^2\neq M(K_4;\w)=w_1^4+6w_1^2w_2+3w_2^2 .
	\]
	Thus a determinant independent of the labelling does not force the absence of even cycles; the correct converse is Theorem~\ref{thm:converse} below.
\end{example}

\begin{remark}[Relation with skew-adjacency matrices]\label{rem:literature}
	By Lemma~\ref{L8}, setting $s=1$ in Theorem~\ref{thm:det} gives
	\begin{equation}\label{eq:skewchar}
		C_{B(G,\lambda)}(x)=\sum_{C}(-1)^{\invo(C)}(-2)^{\comp(C)}\,M\big(G-C;x,1\big),
	\end{equation}
	the sum running over all families $C$ of disjoint even cycles, including the empty one. Hou and Lei \cite[Theorem~2.3]{HouLei2011} proved that, for any orientation of $G$, the coefficient of $x^{n-i}$ in the characteristic polynomial of its skew-adjacency matrix is $\sum_{L}(-2)^{p_e(L)}\,2^{p_o(L)}$, where $L$ runs over the subgraphs of $G$ with $i$ vertices whose components are edges and even cycles, and $p_e(L)$, $p_o(L)$ are the numbers of evenly and oddly oriented cycles of $L$. For the orientation induced by $\lambda$, a cycle $Z$ contributes $-2$ if it is evenly oriented and $2$ otherwise, that is, $(-2)(-1)^{\invo(Z)}$; grouping the subgraphs $L$ according to their family of cycles $C$, the edge components run over the matchings of $G-C$, and the Hou--Lei formula becomes~\eqref{eq:skewchar}. Thus Theorem~\ref{thm:det} is equivalent to the Hou--Lei theorem restricted to acyclic orientations; the same description, for orientations with weighted arcs, was obtained independently by Gong and Xu \cite[Theorem~2.3]{GongXu2012}. The present formulation groups the terms into the matching polynomials $M(G-C;\w)$, uses the weights of Farrell's bivariate polynomial, reads the signs from the labelling, and leads directly to the inversion formula~\eqref{eq:inverse}. Corollary~\ref{cor:noeven} is, for acyclic orientations, one implication of the theorem of Cavers et al.\ \cite{Cavers2012} that $G$ has no even cycles if and only if every skew-adjacency matrix of $G$ has characteristic polynomial $(-i)^nM_G(ix)$; the converse for labellings is Theorem~\ref{thm:converse}.
\end{remark}

\begin{example}
	Let $G$ have vertices $1,\dots,5$ (labelled by themselves) and edges $\{1,2\}$, $\{1,5\}$, $\{2,3\}$, $\{2,5\}$, $\{3,4\}$, $\{3,5\}$. Then
	\[
	A(G,\lambda,\w)=\begin{pmatrix}
		w_1&s&0&0&s\\
		-s&w_1&s&0&s\\
		0&-s&w_1&s&s\\
		0&0&-s&w_1&0\\
		-s&-s&-s&0&w_1
	\end{pmatrix},\qquad
	\det A(G,\lambda,\w)=w_1^5+6w_1^3w_2+7w_1w_2^2 .
	\]
	The only even cycle of $G$ is $Z=1\,2\,3\,5$, of length $4$, and $G-Z$ is the single vertex $4$, with $\det A(G-Z,\lambda,\w)=w_1$. For the direction $1\to2\to3\to5\to1$, only $5\to1$ decreases the label, so $\invo(Z)=1$ (the other direction gives $3$, with the same parity). By~\eqref{eq:inverse},
	\[
	M(G;\w)=\big(w_1^5+6w_1^3w_2+7w_1w_2^2\big)+(-1)^{1}\,2\,w_2^{2}\,w_1=w_1^5+6w_1^3w_2+5w_1w_2^2,
	\]
	in agreement with the direct count: $G$ has $6$ edges and $5$ pairs of disjoint edges. Equivalently,~\eqref{eq:det} gives $\det A=M(G;\w)+(-1)^1(-2)\,w_2^2\,w_1$.
\end{example}

\subsection{Real roots}

Combining Theorem~\ref{thm:divides} with Corollary~\ref{cor:noeven} gives a short proof of the Heilmann--Lieb theorem. The argument is Godsil's \cite{Godsil1981}; the only difference is that the real-rootedness for forests is derived here from the matching matrix instead of the adjacency matrix.

\begin{corollary}[Heilmann--Lieb \cite{HeilmannLieb1972}]\label{cor:HL}
	For every graph $G$, all roots of the acyclic polynomial $M_G(x)=M(G;x,-1)$ are real.
\end{corollary}

\begin{proof}
	First let $T$ be a forest with any labelling $\lambda$. Corollary~\ref{cor:noeven} gives the identity $M(T;w_1,s^2)=\det(w_1I+sB)$ in $\mathbb{Z}[w_1,s]$, with $B=B(T,\lambda)$. Substituting $s=i$ (so $w_2=-1$) and $w_1=x$, we get $M_T(x)=\det(xI+iB)$. Since $B$ is real and skew-symmetric, $iB$ is Hermitian, so its eigenvalues $\mu_1,\dots,\mu_n$ are real and $M_T(x)=\prod_j(x+\mu_j)$ has only real roots.

	Now let $G$ be connected and $v$ a vertex of $G$. By Theorem~\ref{thm:divides}, $M(T_v(G);\w)=M(G;\w)\,Q(\w)$ with $Q\in\mathbb{Z}[w_1,w_2]$; specializing $w_1 = x$, $w_2=-1$ shows that $M_G(x)$ divides the real-rooted polynomial $M_{T_v(G)}(x)$, so $M_G$ is real-rooted. For an arbitrary graph, $M_G$ is the product of the acyclic polynomials of its components.
\end{proof}

\section{Labellings for which the determinant is the matching polynomial}\label{sec:good}

By Corollary~\ref{cor:noeven}, $\det A(G,\lambda,\w)=M(G;\w)$ for every labelling of a graph without even cycles. We call a labelling $\lambda$ of $G$ \emph{good} if $\det A(G,\lambda,\w)=M(G;\w)$. By Theorem~\ref{thm:det}, $\lambda$ is good if and only if
\begin{equation}\label{eq:good}
	\sum_{C\neq\emptyset}(-1)^{\invo(C)}(-2)^{\comp(C)}\,w_2^{|V(C)|/2}\,M(G-C;\w)=0,
\end{equation}
which can only happen through cancellations between different families of even cycles. Since $(-1)^{\invo(C)}$ depends only on the acyclic orientation induced by $\lambda$, whether $\lambda$ is good depends only on that orientation.

The following theorem shows that, although some graphs with even cycles have good labellings, no such graph has \emph{only} good labellings. It is the converse of Corollary~\ref{cor:noeven}. We first collect three lemmas.

For an integer $N\ge0$, a \emph{descent} of a permutation $\pi$ of $\{1,\dots,N\}$ is an index $i\in\{1,\dots,N-1\}$ with $\pi(i)>\pi(i+1)$, that is, a decrease in the sequence of values $\big(\pi(1),\pi(2),\dots,\pi(N)\big)$; more generally, a descent of a sequence of distinct numbers $(x_1,\dots,x_N)$ is an index $i$ with $x_i>x_{i+1}$. The \emph{Eulerian polynomial} is
\[
A_N(t)=\sum_{\pi\in S_N}t^{\operatorname{des}(\pi)},
\]
where $\operatorname{des}(\pi)$ is the number of descents of $\pi$. For instance $A_1(t)=1$, $A_2(t)=1+t$ and $A_3(t)=1+4t+t^2$.

For a quantity $X(\lambda)$ depending on a labelling $\lambda$ of $G$, we write $\mathbb{E}[X(\lambda)]=\frac{1}{n!}\sum_\lambda X(\lambda)$ for its average over all labellings of $G$; equivalently, its expectation when $\lambda$ is chosen uniformly at random.

\begin{lemma}[Expected sign of an even cycle]\label{lem:expected-sign}
	Let $Z$ be a cycle of even length $k$ in a graph $G$ with $n$ vertices. Then the average of $(-1)^{\invo_\lambda(Z)}$ over all labellings $\lambda$ of $G$ is
	\[
	\mathbb{E}\big[(-1)^{\invo_\lambda(Z)}\big]=\frac{1}{n!}\sum_{\lambda}(-1)^{\invo_\lambda(Z)}=-\frac{A_{k-1}(-1)}{(k-1)!}.
	\]
\end{lemma}

\begin{proof}
	For a labelling $\lambda$, order the labels of the $k$ vertices of $Z$ increasingly, and let $\rho_\lambda$ assign to each vertex of $Z$ its position in this order; thus $\rho_\lambda$ is a bijection from $V(Z)$ onto $\{1,\dots,k\}$, which we call the \emph{relative order} of $\lambda$ on $Z$. Each step of $Z$ compares the labels of two vertices of $Z$, and $\lambda(u)<\lambda(v)$ if and only if $\rho_\lambda(u)<\rho_\lambda(v)$; hence $\invo_\lambda(Z)$ depends only on $\rho_\lambda$. For a bijection $\rho\colon V(Z)\to\{1,\dots,k\}$ we write $\invo(\rho)$ for the number of steps of $Z$ that decrease $\rho$, so that $\invo_\lambda(Z)=\invo(\rho_\lambda)$. Moreover, each of the $k!$ bijections $\rho$ equals $\rho_\lambda$ for exactly $\binom{n}{k}(n-k)!=n!/k!$ labellings $\lambda$: choose the set of labels used on $V(Z)$, place them as prescribed by $\rho$, and label the remaining vertices arbitrarily. Grouping the labellings according to $\rho_\lambda$,
	\[
	\mathbb{E}\big[(-1)^{\invo_\lambda(Z)}\big]=\frac{1}{n!}\sum_{\rho}\ \sum_{\lambda:\,\rho_\lambda=\rho}(-1)^{\invo(\rho)}=\frac{1}{n!}\sum_{\rho}\frac{n!}{k!}(-1)^{\invo(\rho)}=\frac{1}{k!}\sum_{\rho}(-1)^{\invo(\rho)} .
	\]
	Fix a direction of traversal of $Z$; by Lemma~\ref{L9}(2), the parity of $\invo$ does not depend on this choice. For a vertex $y$ of $Z$, let $y=y_1,y_2,\dots,y_k$ be the vertices of $Z$ in the order of traversal starting at $y$.

	To each bijection $\rho\colon V(Z)\to\{1,\dots,k\}$ we associate the pair $(y,\pi)$, where $y$ is the vertex with $\rho(y)=k$ and $\pi\in S_{k-1}$ is given by $\pi(i)=\rho(y_{i+1})$ for $i=1,\dots,k-1$; this is a permutation of $\{1,\dots,k-1\}$ because $\rho$ takes the value $k$ only at $y$. Conversely, a pair $(y,\pi)\in V(Z)\times S_{k-1}$ determines $\rho$ by $\rho(y_1)=k$ and $\rho(y_{i+1})=\pi(i)$. Hence $\rho\mapsto(y,\pi)$ is a bijection between the $k!$ bijections $\rho$ and the $k\cdot(k-1)!$ pairs in $V(Z)\times S_{k-1}$.

	Traversing $Z$ from $y$, the values of $\rho$ met are $k,\pi(1),\dots,\pi(k-1)$, and then $k$ again. The first step decreases $\rho$, the last step increases it, and the remaining steps decrease $\rho$ exactly at the descents of $\pi$. Since $\invo(\rho)$ does not depend on the starting vertex, $\invo(\rho)=1+\operatorname{des}(\pi)$.

	By this bijection,
	\[
	\sum_{\rho}(-1)^{\invo(\rho)}=\sum_{y\in V(Z)}\ \sum_{\pi\in S_{k-1}}\big(-(-1)^{\operatorname{des}(\pi)}\big)=-k\,A_{k-1}(-1),
	\]
	and dividing by $k!$ gives $\mathbb{E}\big[(-1)^{\invo_\lambda(Z)}\big]=-k\,A_{k-1}(-1)/k!=-A_{k-1}(-1)/(k-1)!$.
\end{proof}

For $k=4$ this gives $-A_3(-1)/3!=-(1-4+1)/6=\tfrac13$: a $4$-cycle has sign $+1$ for two thirds of the labellings and $-1$ for one third. For cycles of length $6$ and $8$ the averages are $-\tfrac2{15}$ and $\tfrac{17}{315}$.

\begin{lemma}[A classical fact]\label{lem:eulerian}
	If $N$ is odd, then $A_N(-1)\neq0$. More precisely, $A_N(-1)=(-1)^{(N-1)/2}T_N$, where $T_N$ is the $N$-th tangent number, defined by $\tan x=\sum_{N\ge1}T_N\,\frac{x^N}{N!}$.
\end{lemma}

\begin{proof}
	The exponential generating function of the Eulerian polynomials is
	\[
	\sum_{N\ge0}A_N(t)\,\frac{x^N}{N!}=\frac{t-1}{t-e^{(t-1)x}}
	\]
	(see \cite{Stanley2012}). At $t=-1$ the right-hand side becomes $\frac{-2}{-1-e^{-2x}}=\frac{2}{1+e^{-2x}}=1+\tanh x$. Hence, for $N\ge1$, $A_N(-1)/N!$ is the coefficient of $x^N$ in $\tanh x=x-\tfrac13x^3+\tfrac2{15}x^5-\tfrac{17}{315}x^7+\cdots$.

	It remains to see that these coefficients do not vanish for odd $N$. Recall that $\tan x=\sum_{N\ge1}T_N\,\frac{x^N}{N!}$, and $T_N=0$ for even $N$, since $\tan x$ is an odd function. From $(\tan x)'=1+\tan^2x$, comparing the coefficients of $x^{N}$ gives
	\[
	\frac{T_{N+1}}{N!}=[N=0]+\sum_{i+j=N}\frac{T_i}{i!}\,\frac{T_j}{j!}\qquad(N\ge0),
	\]
	where we use the Iverson bracket: for a statement $P$, $[P]=1$ if $P$ is true and $[P]=0$ otherwise.
	Thus $T_1=1$, and by induction $T_{N+1}>0$ for every even $N\ge2$, because the term $i=1$, $j=N-1$ is positive and all terms are non-negative. Finally, $\tanh x=-i\tan(ix)$, so for odd $N$ the coefficient of $x^N$ in $\tanh x$ is $-i\cdot i^{N}\,T_N/N!=(-1)^{(N-1)/2}\,T_N/N!\neq0$.
\end{proof}

The third lemma describes how a labelling changes when two consecutive labels on an edge are exchanged.

\begin{lemma}[Transposition of consecutive labels]\label{lem:transposition}
	Let $\lambda$ be a labelling of $G$ and let $e=uv$ be an edge with $\lambda(v)=\lambda(u)+1$. Let $\lambda'$ be the labelling obtained by exchanging the labels of $u$ and $v$. Then, for every even cycle $Z$ of $G$,
	\[
	(-1)^{\invo_{\lambda'}(Z)}=\begin{cases}-(-1)^{\invo_\lambda(Z)}, & \text{if } e\in E(Z),\\ (-1)^{\invo_\lambda(Z)}, & \text{if } e\notin E(Z).\end{cases}
	\]
\end{lemma}

\begin{proof}
	The number $\invo_\lambda(Z)$ only compares the labels of vertices that are consecutive on $Z$. Let $j=\lambda(u)$, so that $\lambda(v)=j+1$. For every vertex $w\neq u,v$ we have either $\lambda(w)<j$, and then $w$ precedes both $u$ and $v$ in $\lambda$ and in $\lambda'$, or $\lambda(w)>j+1$, and then $w$ follows both; no label lies strictly between $j$ and $j+1$. The labels of the other vertices are not changed. Hence the only comparison that changes is the one between $u$ and $v$, which is a step of $Z$ exactly when $e\in E(Z)$. Therefore $\invo_{\lambda'}(Z)=\invo_\lambda(Z)\pm1$ if $e\in E(Z)$, and $\invo_{\lambda'}(Z)=\invo_\lambda(Z)$ otherwise.
\end{proof}

Lemma~\ref{lem:transposition} is the starting point of a combinatorial approach to Theorem~\ref{thm:converse}, which we carry out in Proposition~\ref{prop:chordless} when some shortest even cycle has no chords; for the general case we conclude by an averaging argument, using Lemmas~\ref{lem:expected-sign} and~\ref{lem:eulerian}.

\begin{theorem}\label{thm:converse}
	A graph $G$ has no cycle of even length if and only if every labelling of $G$ is good, that is, $\det A(G,\lambda,\w)=M(G;\w)$ for every labelling $\lambda$.
\end{theorem}

\begin{proof}
	If $G$ has no even cycles, every labelling is good by Corollary~\ref{cor:noeven}. Conversely, suppose that $G$ has an even cycle, let $k$ be the smallest length of an even cycle of $G$, and let $\mathcal{C}_k$ be the set of cycles of length $k$ in $G$.

	\emph{Step 1: a coefficient.} We compute the coefficient of $w_1^{n-k}w_2^{k/2}$ in $\det A(G,\lambda,\w)-M(G;\w)$. In~\eqref{eq:det}, a family $C$ contributes monomials $w_1^{\,n-|V(C)|-2j}w_2^{\,|V(C)|/2+j}$ with $j\ge0$. Every cycle of $C$ has at least $k$ vertices, so $|V(C)|/2+j=k/2$ forces $C$ to consist of a single cycle $Z\in\mathcal{C}_k$ and $j=0$, and the coefficient of $w_1^{n-k}$ in $M(G-Z;\w)$ is $1$. Hence the coefficient is $-2f(\lambda)$, where
	\[
	f(\lambda)=\sum_{Z\in\mathcal{C}_k}(-1)^{\invo_\lambda(Z)}.
	\]

	\emph{Step 2: the average of $f$ is not zero.} By linearity and Lemma~\ref{lem:expected-sign},
	\[
	\mathbb{E}[f(\lambda)]=\sum_{Z\in\mathcal{C}_k}\mathbb{E}\big[(-1)^{\invo_\lambda(Z)}\big]=-|\mathcal{C}_k|\,\frac{A_{k-1}(-1)}{(k-1)!},
	\]
	which is non-zero by Lemma~\ref{lem:eulerian}, because $k-1$ is odd and $\mathcal{C}_k\neq\emptyset$.

	\emph{Step 3: conclusion.} An average of numbers that are all zero is zero. Since $\mathbb{E}[f(\lambda)]\neq0$ by Step~2, some labelling $\lambda$ satisfies $f(\lambda)\neq0$, and by Step~1 the coefficient of $w_1^{n-k}w_2^{k/2}$ in $\det A(G,\lambda,\w)-M(G;\w)$ is $-2f(\lambda)\neq0$; that is, $\lambda$ is not good.
\end{proof}

The averaging argument shows that a bad labelling exists without exhibiting one. When a shortest even cycle has no chords, the transpositions of Lemma~\ref{lem:transposition} give a direct combinatorial proof, which also locates a bad labelling among $2^{k/2}$ explicit candidates.

\begin{proposition}\label{prop:chordless}
	Let $G$ be a graph containing an even cycle, let $k$ be the smallest length of an even cycle of $G$, and suppose that some cycle $D$ of length $k$ has no chords. Write $D=v_1v_2\cdots v_k$, let $\mathcal{N}=\{v_1v_2,v_3v_4,\dots,v_{k-1}v_k\}$, and let $\lambda$ be a labelling with $\lambda(v_i)=i$ for $1\le i\le k$. For $T\subseteq \mathcal{N}$, let $\lambda_T$ be the labelling defined by $\lambda_T(v_{2j-1})=2j$ and $\lambda_T(v_{2j})=2j-1$ if $v_{2j-1}v_{2j}\in T$, and $\lambda_T(v)=\lambda(v)$ for all other vertices $v$; that is, $\lambda_T$ is obtained from $\lambda$ by exchanging the labels of the two ends of every edge of $T$. Then $\lambda_T$ is not good for some $T\subseteq \mathcal{N}$.
\end{proposition}

\begin{proof}
	Let $f$ be as in Step~1 of the proof of Theorem~\ref{thm:converse}; it suffices to show that $f(\lambda_T)\neq0$ for some $T$. Each $\lambda_T$ is a labelling of $G$, obtained from $\lambda$ by exchanging the labels $2j-1$ and $2j$ of the ends of each edge $v_{2j-1}v_{2j}\in T$. These exchanges move pairwise disjoint pairs of labels and of vertices, so they can be performed one at a time and in any order, and in every intermediate labelling the two ends of each edge of $\mathcal{N}$ still carry the consecutive labels $2j-1$ and $2j$. Hence Lemma~\ref{lem:transposition} applies at each step, and the sign of a cycle $Z$ changes once for each edge of $T$ that belongs to $Z$. Therefore,
	\[
	(-1)^{\invo_{\lambda_T}(Z)}=(-1)^{|T\cap E(Z)|}\,(-1)^{\invo_\lambda(Z)}\qquad\text{for every }Z\in\mathcal{C}_k .
	\]
	Summing over $Z\in\mathcal{C}_k$, we get $f(\lambda_T)=\sum_{Z\in\mathcal{C}_k}(-1)^{|T\cap E(Z)|}(-1)^{\invo_\lambda(Z)}$. Consider the alternating sum
	\[
	S:=\sum_{T\subseteq \mathcal{N}}(-1)^{|T|}f(\lambda_T)=\sum_{Z\in\mathcal{C}_k}(-1)^{\invo_\lambda(Z)}\sum_{T\subseteq \mathcal{N}}(-1)^{|T|}(-1)^{|T\cap E(Z)|}.
	\]
	Recall the Iverson bracket $[P]$ from the proof of Lemma~\ref{lem:eulerian}; thus $[e\in E(Z)]$ is the indicator function of $E(Z)$ evaluated at $e$, equal to $1$ if $e\in E(Z)$ and to $0$ otherwise. Fix $Z$ and put $a_e=-(-1)^{[e\in E(Z)]}$ for $e\in \mathcal{N}$. Since $|T|=\sum_{e\in T}1$ and $|T\cap E(Z)|=\sum_{e\in T}[e\in E(Z)]$, the inner sum is
	\[
	\sum_{T\subseteq \mathcal{N}}\prod_{e\in T}a_e=\prod_{e\in \mathcal{N}}(1+a_e)=\prod_{e\in \mathcal{N}}\Big(1-(-1)^{[e\in E(Z)]}\Big),
	\]
	where the first equality is obtained by expanding the product on the right, choosing for each $e\in \mathcal{N}$ either the term $1$ (if $e\notin T$) or the term $a_e$ (if $e\in T$). Each factor equals $1-(-1)=2$ if $e\in E(Z)$ and $1-1=0$ if $e\notin E(Z)$. Hence the product equals $2^{|\mathcal{N}|}=2^{k/2}$ if $\mathcal{N}\subseteq E(Z)$ and $0$ otherwise, and
	\[
	S=2^{k/2}\sum_{\substack{Z\in\mathcal{C}_k\\ \mathcal{N}\subseteq E(Z)}}(-1)^{\invo_\lambda(Z)} .
	\]
	If $Z\in\mathcal{C}_k$ contains $\mathcal{N}$, then $V(Z)=V(D)$, because $\mathcal{N}$ covers the $k$ vertices of $D$; as $D$ has no chords, the subgraph induced by $V(D)$ is $D$, so $Z=D$. Therefore $S=\pm2^{k/2}\neq0$, and $f(\lambda_T)\neq0$ for some $T\subseteq \mathcal{N}$.
\end{proof}

The hypothesis of Proposition~\ref{prop:chordless} holds, for instance, for every bipartite graph, since a chord of a shortest even cycle in a bipartite graph would create a shorter even cycle. The matching $\mathcal{N}$ cannot be replaced by a path of $D$, because one of the reorientations of the path would form a directed cycle with the remaining edge of $D$, and such an orientation is not induced by any labelling. When every shortest even cycle has chords, as in $K_4$, several cycles of length $k$ may contain $\mathcal{N}$, and the sum $S$ may vanish; Theorem~\ref{thm:converse} covers this case.

\begin{remark}\label{rem:constant}
	The condition that $\det A(G,\lambda,\w)$ does not depend on $\lambda$ is weaker than the condition of Theorem~\ref{thm:converse}, as Example~\ref{ex:K4} shows; the same happens for every complete graph $K_n$ with $n\ge4$. An exhaustive search shows that $46$ graphs with at most $7$ vertices contain even cycles and nevertheless have a determinant independent of the labelling.
\end{remark}

\begin{remark}\label{rem:wangzhou}
	Cavers et al.\ \cite{Cavers2012} asked whether the equality between the characteristic polynomial of \emph{some} skew-adjacency matrix of $G$ and $(-i)^nM_G(ix)$ forces $G$ to have no even cycles. Wang and Zhou \cite{WangZhou2013} answered this negatively: if $G$ consists of two cycles of length $2m$ ($m\ge2$) sharing exactly one vertex, oriented so that one cycle is evenly and the other oddly oriented, the equality holds. Such an orientation can be chosen acyclic, since each cycle can be oriented acyclically with either parity and a directed cycle cannot pass through a cut vertex from one block to the other. Hence graphs with even cycles and good labellings exist; the smallest graph in that family has $7$ vertices. Below we determine the smallest graphs with this property; the complete bipartite graphs $K_{r,m}$ are studied in \cite{MiraAlbanesKrm}, where it is shown, for instance, that $K_{2,m}$ has a good labelling if and only if $m$ is a perfect square.
\end{remark}

\begin{figure}[ht]
	\centering
	\begin{tikzpicture}[
		v/.style={circle,draw,fill=white,inner sep=1.2pt,minimum size=5mm,font=\small},
		e/.style={semithick},
		g/.style={gray!45,thin}]
		\newcommand{\gemvertices}{%
			\node[v] (1) at (0,0) {$1$}; \node[v] (5) at (1,0) {$5$};
			\node[v] (3) at (2,0) {$3$}; \node[v] (4) at (3,0) {$4$};
			\node[v] (2) at (1.5,1.6) {$2$};}
		\begin{scope}
			\gemvertices
			\draw[e] (1)--(5)--(3)--(4); \draw[e] (2)--(1); \draw[e] (2)--(5); \draw[e] (2)--(3); \draw[e] (2)--(4);
			\node[font=\small] at (1.5,-0.8) {gem};
		\end{scope}
		\begin{scope}[xshift=4.3cm]
			\gemvertices
			\draw[g] (3)--(4); \draw[g] (2)--(5); \draw[g] (2)--(4);
			\draw[e] (2)--(1)--(5)--(3)--(2);
			\node[align=center,font=\small] at (1.5,-0.95) {$Z_1=2\,1\,5\,3$\\ $\invo=3$};
		\end{scope}
		\begin{scope}[xshift=8.6cm]
			\gemvertices
			\draw[g] (1)--(5); \draw[g] (2)--(1); \draw[g] (2)--(3);
			\draw[e] (2)--(5)--(3)--(4)--(2);
			\node[align=center,font=\small] at (1.5,-0.95) {$Z_2=2\,5\,3\,4$\\ $\invo=2$};
		\end{scope}
	\end{tikzpicture}
	\caption{The gem $K_1\vee P_4$ with a good labelling, and its two $4$-cycles (the remaining edges in grey). The signs $(-1)^{\invo(Z_1)}=-1$ and $(-1)^{\invo(Z_2)}=1$ cancel.}
	\label{fig:gem}
\end{figure}
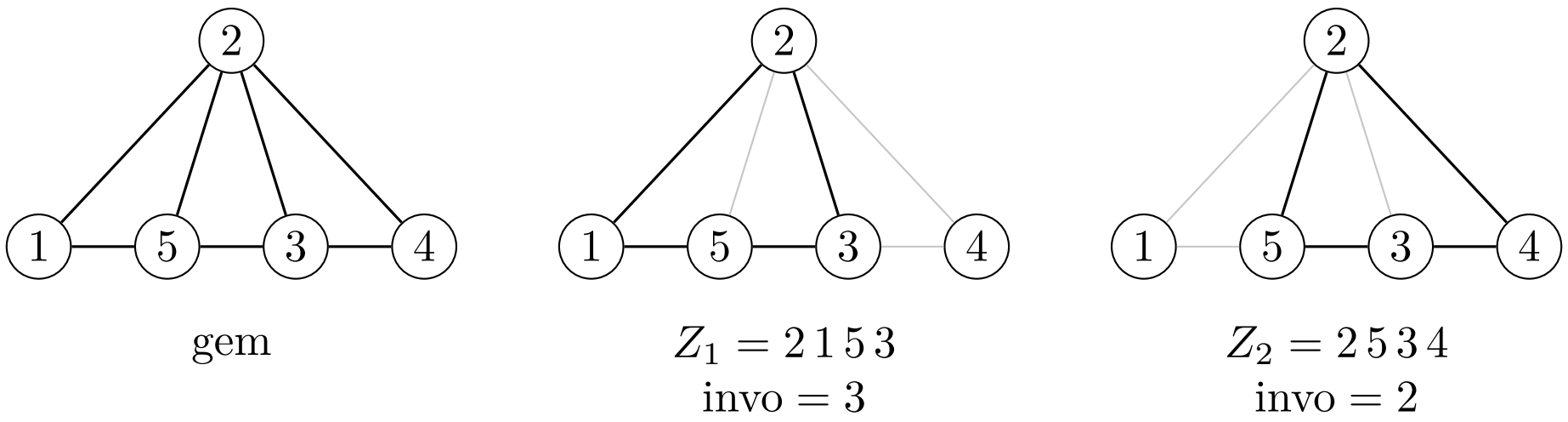

\begin{example}[The gem]\label{ex:gem}
	The \emph{gem} $K_1\vee P_4$ consists of a path $P_4$ together with a vertex adjacent to all its vertices. Label its vertices $1,\dots,5$ so that its edges are
	\[
	\{1,2\},\ \{1,5\},\ \{2,3\},\ \{2,4\},\ \{2,5\},\ \{3,4\},\ \{3,5\},
	\]
	so that $2$ is the vertex of degree $4$ and $1\,5\,3\,4$ is the path (Figure~\ref{fig:gem}). The gem has exactly two even cycles, $Z_1=2\,1\,5\,3$ and $Z_2=2\,5\,3\,4$, which share the vertex $2$, and $G-Z_1$ and $G-Z_2$ are single vertices. Traversing $2\to1\to5\to3\to2$, the steps $2\to1$, $5\to3$, $3\to2$ decrease the label, so $\invo(Z_1)=3$; traversing $2\to5\to3\to4\to2$, the steps $5\to3$ and $4\to2$ decrease it, so $\invo(Z_2)=2$. By Theorem~\ref{thm:det},
	\[
	\det A(G,\lambda,\w)=M(G;\w)+\big[(-1)^3+(-1)^2\big](-2)\,w_2^{2}\,w_1=M(G;\w)=w_1^5+7w_1^3w_2+7w_1w_2^2 ,
	\]
	so this labelling is good.
\end{example}

\begin{proposition}\label{prop:small}
	No graph with at most $4$ vertices that contains an even cycle has a good labelling. Among graphs with $5$ vertices, the gem is the only one with an even cycle and a good labelling.
\end{proposition}

\begin{proof}
	An even cycle has at least $4$ vertices, so a graph $G$ with at most $4$ vertices that contains an even cycle has exactly $4$ vertices, and its even cycles are $4$-cycles through all of them. Thus $G$ consists of a $4$-cycle together with $0$, $1$ or $2$ of its diagonals, that is, $G$ is $C_4$, $K_4$ minus an edge or $K_4$, with $1$, $1$ and $3$ four-cycles, respectively. Any two $4$-cycles share all the vertices, so the families in~\eqref{eq:good} are single cycles $Z$ with $G-Z$ empty, and~\eqref{eq:good} reduces to $-2w_2^2\sum_Z(-1)^{\invo(Z)}=0$. This is impossible, since an odd number of signs $\pm1$ cannot add up to $0$. Now let $G$ have $5$ vertices and contain an even cycle. Its even cycles are $4$-cycles, and any two of them share at least $3$ vertices, so again the families in~\eqref{eq:good} are single $4$-cycles $Z$, now with $M(G-Z;\w)=w_1$. Hence a labelling is good if and only if $\sum_Z(-1)^{\invo(Z)}=0$, which requires an even number of $4$-cycles. We show that $|\mathcal{C}_4(G)|$ is odd unless $G$ is the gem; since the gem has a good labelling by Example~\ref{ex:gem}, this proves the statement.

	Fix a $4$-cycle $D=abcd$ of $G$, let $U=\{a,b,c,d\}$, let $x$ be the fifth vertex, let $H=G[U]$ be the subgraph of $G$ induced by $U$, and let $N(x)$ be the set of vertices adjacent to $x$. Every $4$-cycle of $G$ either lies in $H$ or has the form $x\,u\,y\,w$, with $u,w\in N(x)$ and $y\in U\setminus\{u,w\}$ adjacent to $u$ and $w$. Hence, writing $\mathcal{C}_4(G)$ and $\mathcal{C}_4(H)$ for the sets of $4$-cycles of $G$ and of $H$, as in Theorem~\ref{thm:converse},
	\begin{equation}\label{eq:c4count}
	|\mathcal{C}_4(G)|=|\mathcal{C}_4(H)|+\sum_{\{u,w\}\subseteq N(x)}c(u,w),
	\end{equation}
	where $c(u,w)$ is the number of vertices of $U\setminus\{u,w\}$ adjacent in $H$ to both $u$ and $w$. By the first part of the proof, $H$ is $C_4$, $K_4$ minus an edge or $K_4$, and $|\mathcal{C}_4(H)|$ is odd. A direct check in these three graphs shows that $c(u,w)\in\{0,2\}$ for every pair, except when $H$ is $K_4$ minus an edge and $uw$ is one of the four edges of $D$, in which case $c(u,w)=1$. Therefore, by~\eqref{eq:c4count}, $|\mathcal{C}_4(G)|$ is even only if $H$ is $K_4$ minus an edge and an odd number of edges of $D$ have both ends in $N(x)$. Since any three vertices of $D$ span two of its edges and all four span four, this happens only when $N(x)$ consists of two consecutive vertices of $D$. If $ac$ is the diagonal of $H$, each edge of $D$ joins $a$ or $c$ to $b$ or $d$, so we may assume $N(x)=\{a,b\}$; then $a$ is adjacent to all other vertices and $x\,b\,c\,d$ is a path, that is, $G$ is the gem.
\end{proof}

\begin{remark}[Graphs with at most six vertices]\label{rem:goodcomp}
	By Proposition~\ref{prop:small}, the gem is the only graph with at most $5$ vertices that contains an even cycle and admits a good labelling. An exhaustive computer search over all graphs with $6$ vertices and all their acyclic orientations, using~\eqref{eq:good}, shows that exactly ten of them have this property: the gem with an isolated vertex added, and the following nine connected graphs, given by their edge lists ($ij$ stands for $\{i,j\}$):
	\begin{center}
	\small
	\begin{tabular}{ll}
		\toprule
		edges & description\\
		\midrule
		$12, 15, 23, 24, 25, 26, 34, 45$ & gem with a pendant vertex at the vertex of degree $4$\\
		$12, 15, 23, 24, 25, 34, 45, 56$ & gem with a pendant vertex at an inner vertex of the path\\
		$15, 16, 25, 26, 35, 36, 45, 46$ & $K_{2,4}$ (cf.\ \cite{MiraAlbanesKrm})\\
		$15, 16, 25, 26, 35, 36, 45, 46, 56$ & $K_{2,4}$ plus the edge joining the part of size $2$\\
		$12, 13, 15, 16, 23, 26, 34, 36, 45$ & \\
		$12, 14, 15, 16, 23, 26, 34, 36, 45, 46$ & \\
		$12, 13, 24, 25, 26, 34, 35, 36, 46, 56$ & \\
		$12, 13, 16, 23, 24, 25, 36, 45, 46, 56$ & \\
		$12, 13, 14, 23, 24, 25, 26, 34, 35, 36, 46$ & \\
		\bottomrule
	\end{tabular}
	\end{center}
	Characterizing the graphs that admit a good labelling remains open, already for the fans $K_1\vee P_k$; for complete bipartite graphs see \cite{MiraAlbanesKrm}.
\end{remark}

\subsection{Arbitrary orientations}\label{subsec:orient}

The proofs of Lemma~\ref{L10} and Theorem~\ref{thm:det} use the labelling only through the signs $b_{ij}$, so they extend to any orientation $\sigma$ of $G$. Let $G^\sigma$ be the oriented graph obtained from $G$ by orienting its edges according to $\sigma$, let $S=S(G^\sigma)$ be its skew-adjacency matrix, and put $A^\sigma(G,\w)=w_1I_n+sS$. For an even cycle $Z$, let $\beta_\sigma(Z)$ be the number of edges of $Z$ traversed against $\sigma$ when going around $Z$; it plays the role of $\invo_\lambda(Z)$, with which it coincides when $\sigma$ is induced by a labelling $\lambda$. Its parity does not depend on the direction of traversal: reversing the direction exchanges the edges traversed along and against $\sigma$, so $\beta_\sigma(Z)$ becomes $|E(Z)|-\beta_\sigma(Z)$, and $|E(Z)|$ is even. With $\beta_\sigma$ in place of $\invo_\lambda$, the same proofs give
\begin{equation}\label{eq:det-sigma}
	\det A^\sigma(G,\w)=M(G;\w)+\sum_{C\neq\emptyset}\prod_{Z\in C}\Big(-2(-1)^{\beta_\sigma(Z)}\Big)\,w_2^{|V(C)|/2}\,M(G-C;\w),
\end{equation}
which for $s=1$ is the theorem of Hou and Lei (Remark~\ref{rem:literature}). We call $\sigma$ \emph{good} if $\det A^\sigma(G,\w)=M(G;\w)$, that is, if the characteristic polynomial of $S$ equals $(-i)^nM_G(ix)$; the good labellings are exactly the good acyclic orientations. The question of Cavers et al.\ in Remark~\ref{rem:wangzhou} concerns good orientations; good orientations of complete bipartite graphs, in connection with the Markov equation, are studied in \cite{MiraAlbanesKrm}.

\section{Averaging over labellings and the cycle--matching polynomial}\label{sec:average}

The determinant $\det A(G,\lambda,\w)$ depends on $\lambda$, but its average over all labellings is a graph invariant. In this section we identify it as an $\F$-polynomial. Consider Farrell's family $\F_{\mathrm{cyc}}=\{K_1,K_2\}\cup\{C_k:k\ge3\}$, with weights $w_1$, $w_2$ and $z_k$ for the cycle $C_k$, and the corresponding \emph{cycle--matching polynomial} $\F_{\mathrm{cyc}}(G;w_1,w_2,\mathbf{z})$ \cite{Far2-79}; only the variables $z_k$ with $k\le n$ occur. In the notation of Section~\ref{sec:farrell}, $z_k$ is the weight $w_k$ of $F_k=C_k$; we write $z_k$ to distinguish the weights of the cycles, which will be specialized in Theorem~\ref{thm:average}, from the variables $w_1$ and $w_2$.

\begin{lemma}\label{lem:fcyc}
	For every graph $G$,
	\[
	\F_{\mathrm{cyc}}(G;w_1,w_2,\mathbf{z})=\sum_{C}\Big(\prod_{Z\in C}z_{|Z|}\Big)\,M(G-C;\w),
	\]
	where $C$ runs over all families of pairwise vertex-disjoint cycles of $G$, including the empty family, $|Z|$ denotes the length of the cycle $Z$, and $\w=(w_1,w_2)$.
\end{lemma}

\begin{proof}
	By definition, $\F_{\mathrm{cyc}}(G;w_1,w_2,\mathbf{z})$ is the sum, over all spanning subgraphs $F$ of $G$ whose components are vertices, edges or cycles, of the weights $w_1^{a(F)}w_2^{b(F)}\prod_{Z}z_{|Z|}$, where $a(F)$ and $b(F)$ are the numbers of isolated vertices and of edge components of $F$, and the product runs over the cycle components of $F$. The cycle components of $F$ form a family $C$ of pairwise vertex-disjoint cycles, and the remaining components form a matching of $G-C$ together with its uncovered vertices. Conversely, a family $C$ and a matching of $G-C$ determine a unique such $F$. The weight of $F$ is the product of $\prod_{Z\in C}z_{|Z|}$ and the weight $w_1^{a(F)}w_2^{b(F)}$ of the matching, and for fixed $C$ the sum of the latter over all matchings of $G-C$ is $M(G-C;\w)$.
\end{proof}

For example, if $G$ is a triangle with a pendant vertex $d$, the families are the empty one and the one formed by the triangle, and $\F_{\mathrm{cyc}}(G;w_1,w_2,\mathbf{z})=M(G;\w)+z_3\,M(\{d\};\w)=w_1^4+4w_1^2w_2+w_2^2+z_3w_1$.

Theorem~\ref{thm:det} can be written in the same form. Since $|V(C)|=\sum_{Z\in C}|Z|$, it reads
\[
\det A(G,\lambda,\w)=\sum_{C}\Big(\prod_{Z\in C}\omega_\lambda(Z)\Big)\,M(G-C;\w),
\]
with
\[
\omega_\lambda(Z)=\begin{cases}-2(-1)^{\invo_\lambda(Z)}\,w_2^{|Z|/2}, & |Z|\text{ even},\\ 0, & |Z|\text{ odd},\end{cases}
\]
where $C$ runs over all families of pairwise vertex-disjoint cycles of $G$, including the empty family. Thus $\det A(G,\lambda,\w)$ is obtained from $\F_{\mathrm{cyc}}(G;w_1,w_2,\mathbf{z})$ by giving each cycle $Z$ the weight $\omega_\lambda(Z)$ instead of $z_{|Z|}$. Unlike $z_{|Z|}$, this weight depends on the cycle $Z$ itself and on the labelling $\lambda$, and not only on the length $|Z|$. Averaging over all labellings removes this dependence, and the averages are given by the coefficients of the hyperbolic tangent. Write
\[
\tanh x=\sum_{N\text{ odd}}t_N\,x^N=x-\frac13x^3+\frac2{15}x^5-\frac{17}{315}x^7+\cdots .
\]
By the proof of Lemma~\ref{lem:eulerian}, $t_N=A_N(-1)/N!=(-1)^{(N-1)/2}\,T_N/N!$ for odd $N$.

\begin{lemma}\label{lem:ck}
	Let $Z$ be a cycle of even length $k$ in $G$. Then $\mathbb{E}\big[(-1)^{\invo_\lambda(Z)}\big]=-t_{k-1}$. Moreover, if $Z_1,\dots,Z_l$ are pairwise vertex-disjoint even cycles of $G$, then
	\[
	\mathbb{E}\Big[\prod_{i=1}^{l}(-1)^{\invo_\lambda(Z_i)}\Big]=\prod_{i=1}^{l}\mathbb{E}\big[(-1)^{\invo_\lambda(Z_i)}\big].
	\]
\end{lemma}

\begin{proof}
	For the first statement, Lemma~\ref{lem:expected-sign} and the identity $t_{k-1}=A_{k-1}(-1)/(k-1)!$ give
	\[
	\mathbb{E}\big[(-1)^{\invo_\lambda(Z)}\big]=-\frac{A_{k-1}(-1)}{(k-1)!}=-t_{k-1}.
	\]
	For the second, let $k_i=|V(Z_i)|$ and $K=k_1+\cdots+k_l$. For a labelling $\lambda$, let $\rho_{\lambda,i}$ be the relative order of $\lambda$ on $Z_i$, as in the proof of Lemma~\ref{lem:expected-sign}: the bijection $V(Z_i)\to\{1,\dots,k_i\}$ that assigns to each vertex of $Z_i$ its position when the labels of the vertices of $Z_i$ are ordered increasingly. Each cycle is ordered only among its own vertices, and $(-1)^{\invo_\lambda(Z_i)}=(-1)^{\invo(\rho_{\lambda,i})}$ depends only on $\rho_{\lambda,i}$.

	\emph{Counting.} Fix a tuple $(\rho_1,\dots,\rho_l)$ of relative orders on $Z_1,\dots,Z_l$. A labelling $\lambda$ with $\rho_{\lambda,i}=\rho_i$ for all $i$ is obtained by choosing pairwise disjoint sets of labels of sizes $k_1,\dots,k_l$ for $V(Z_1),\dots,V(Z_l)$, which can be done in $\frac{n!}{k_1!\cdots k_l!\,(n-K)!}$ ways (a multinomial coefficient), placing the labels of each set on $V(Z_i)$ as prescribed by $\rho_i$, in a unique way, and distributing the remaining $n-K$ labels among the remaining vertices, in $(n-K)!$ ways. Hence each tuple occurs for exactly
	\[
	\frac{n!}{k_1!\cdots k_l!\,(n-K)!}\cdot(n-K)!=\frac{n!}{k_1!\cdots k_l!}
	\]
	labellings.

	\emph{Factorization.} Grouping the labellings according to the tuple $(\rho_{\lambda,1},\dots,\rho_{\lambda,l})$,
	\[
	\mathbb{E}\Big[\prod_{i=1}^{l}(-1)^{\invo_\lambda(Z_i)}\Big]=\frac{1}{n!}\sum_{\rho_1,\dots,\rho_l}\frac{n!}{k_1!\cdots k_l!}\prod_{i=1}^{l}(-1)^{\invo(\rho_i)}=\frac{1}{k_1!\cdots k_l!}\sum_{\rho_1,\dots,\rho_l}\ \prod_{i=1}^{l}(-1)^{\invo(\rho_i)} .
	\]
	By distributivity, a sum over tuples of products of factors that each depend on one coordinate is the product of the sums, as in $(a_1+a_2)(b_1+b_2)=a_1b_1+a_1b_2+a_2b_1+a_2b_2$. Hence
	\[
	\mathbb{E}\Big[\prod_{i=1}^{l}(-1)^{\invo_\lambda(Z_i)}\Big]=\prod_{i=1}^{l}\Big(\frac{1}{k_i!}\sum_{\rho_i}(-1)^{\invo(\rho_i)}\Big),
	\]
	and each factor equals $\mathbb{E}\big[(-1)^{\invo_\lambda(Z_i)}\big]$ by the proof of Lemma~\ref{lem:expected-sign}.
\end{proof}

\begin{theorem}\label{thm:average}
	For every graph $G$,
	\[
	\frac{1}{n!}\sum_{\lambda}\det A(G,\lambda,\w)=\F_{\mathrm{cyc}}\big(G;\,w_1,\,w_2,\,\mathbf{z}^*\big),\qquad
	z^*_k=\begin{cases}2\,t_{k-1}\,w_2^{k/2}, & k \text{ even},\\ 0, & k\text{ odd},\end{cases}
	\]
	where $\lambda$ runs over all labellings of $G$; equivalently,
	\[
	\sum_{\lambda}\det A(G,\lambda,\w)=n!\;\F_{\mathrm{cyc}}\big(G;\,w_1,\,w_2,\,\mathbf{z}^*\big).
	\]
	Here $z^*_4=-\tfrac23w_2^2$, $z^*_6=\tfrac{4}{15}w_2^3$, $z^*_8=-\tfrac{34}{315}w_2^4$, $z^*_{10}=\tfrac{124}{2835}w_2^5$.
\end{theorem}

\begin{proof}
	\emph{Step 1: the determinant as a sum over families of cycles.} By the expression of Theorem~\ref{thm:det} given before Lemma~\ref{lem:ck}, $\det A(G,\lambda,\w)=\sum_{C}\big(\prod_{Z\in C}\omega_\lambda(Z)\big)M(G-C;\w)$, where $C$ runs over all families of pairwise vertex-disjoint cycles of $G$, including the empty family, which gives the term $M(G;\w)$. In this expression, $\lambda$ appears only in the weights $\omega_\lambda(Z)$; the polynomials $M(G-C;\w)$ do not depend on $\lambda$.

	\emph{Step 2: averaging term by term.} The average of a finite sum is the sum of the averages, and a factor that does not depend on $\lambda$ can be taken out of the average. Hence
	\[
	\frac{1}{n!}\sum_{\lambda}\det A(G,\lambda,\w)=\sum_{C}\mathbb{E}\Big[\prod_{Z\in C}\omega_\lambda(Z)\Big]\,M(G-C;\w).
	\]
	It remains to compute $\mathbb{E}\big[\prod_{Z\in C}\omega_\lambda(Z)\big]$ for each family $C$.

	\emph{Step 3: families with an odd cycle.} If $C$ contains a cycle of odd length, then $\prod_{Z\in C}\omega_\lambda(Z)=0$ for every labelling $\lambda$, so its average is $0$. Since $z^*_k=0$ for odd $k$, also $\prod_{Z\in C}z^*_{|Z|}=0$. Thus $\mathbb{E}\big[\prod_{Z\in C}\omega_\lambda(Z)\big]=\prod_{Z\in C}z^*_{|Z|}$ in this case.

	\emph{Step 4: families of even cycles.} If all the cycles of $C$ have even length, then
	\[
	\prod_{Z\in C}\omega_\lambda(Z)=\Big(\prod_{Z\in C}\big(-2\,w_2^{|Z|/2}\big)\Big)\prod_{Z\in C}(-1)^{\invo_\lambda(Z)},
	\]
	and the first product does not depend on $\lambda$. The cycles of $C$ are pairwise vertex-disjoint, so by both statements of Lemma~\ref{lem:ck},
	\[
	\mathbb{E}\Big[\prod_{Z\in C}(-1)^{\invo_\lambda(Z)}\Big]=\prod_{Z\in C}\mathbb{E}\big[(-1)^{\invo_\lambda(Z)}\big]=\prod_{Z\in C}\big(-t_{|Z|-1}\big).
	\]
	Therefore
	\[
	\mathbb{E}\Big[\prod_{Z\in C}\omega_\lambda(Z)\Big]=\prod_{Z\in C}\big(-2\,w_2^{|Z|/2}\big)\big(-t_{|Z|-1}\big)=\prod_{Z\in C}2\,t_{|Z|-1}\,w_2^{|Z|/2}=\prod_{Z\in C}z^*_{|Z|}.
	\]

	\emph{Step 5: conclusion.} By Steps 2--4,
	\[
	\frac{1}{n!}\sum_{\lambda}\det A(G,\lambda,\w)=\sum_{C}\Big(\prod_{Z\in C}z^*_{|Z|}\Big)\,M(G-C;\w),
	\]
	where $C$ runs over all families of pairwise vertex-disjoint cycles of $G$. By Lemma~\ref{lem:fcyc} with $\mathbf{z}=\mathbf{z}^*$, the right-hand side is $\F_{\mathrm{cyc}}(G;w_1,w_2,\mathbf{z}^*)$. Multiplying by $n!$ gives the second form of the statement.
\end{proof}

For example, for the $4$-cycle $C_4$, Theorem~\ref{thm:det} gives $\det A(C_4,\lambda,\w)=M(C_4;\w)-2w_2^2$ for the two thirds of the labellings with $\invo_\lambda(C_4)$ even, and $M(C_4;\w)+2w_2^2$ for the remaining third. The average is $M(C_4;\w)+\big(-2\cdot\tfrac23+2\cdot\tfrac13\big)w_2^2=M(C_4;\w)-\tfrac23w_2^2=M(C_4;\w)+z^*_4$, in agreement with the theorem.

We write $\bar A(G;\w)$ for this average.

\begin{proposition}[{Yan, Yeh and Zhang \cite[Theorem~15]{YanYehZhang2005}}]\label{prop:orient-average}
	The average of $\det A^\sigma(G,\w)$ over all $2^{|E(G)|}$ orientations $\sigma$ of $G$ equals $M(G;\w)$.
\end{proposition}

\begin{proof}
	\emph{Step 1: averaging term by term.} In~\eqref{eq:det-sigma}, the orientation $\sigma$ appears only in the signs $(-1)^{\beta_\sigma(Z)}$. Averaging over the $2^{|E(G)|}$ orientations, the average of $\det A^\sigma(G,\w)$ equals $M(G;\w)$ plus the sum, over all non-empty families $C$ of pairwise vertex-disjoint even cycles, of
	\[
	(-2)^{\comp(C)}\,w_2^{|V(C)|/2}\,M(G-C;\w)\cdot\frac{1}{2^{|E(G)|}}\sum_{\sigma}\prod_{Z\in C}(-1)^{\beta_\sigma(Z)} .
	\]
	It suffices to show that the last sum is $0$ for every non-empty family $C$.

	\emph{Step 2: pairing the orientations.} Fix a non-empty family $C$, a cycle $Z_0\in C$ and an edge $e$ of $Z_0$. For an orientation $\sigma$, let $\sigma'$ be the orientation obtained from $\sigma$ by reversing $e$. The map $\sigma\mapsto\sigma'$ is a bijection of the set of all orientations of $G$ onto itself, with $(\sigma')'=\sigma$ and $\sigma'\neq\sigma$, so it splits the $2^{|E(G)|}$ orientations into pairs $\{\sigma,\sigma'\}$.

	\emph{Step 3: the sign changes.} When going around $Z_0$, the edge $e$ is traversed along $\sigma$ if and only if it is traversed against $\sigma'$, and the other edges of $Z_0$ have the same orientation in $\sigma$ and $\sigma'$. Hence $\beta_{\sigma'}(Z_0)=\beta_\sigma(Z_0)\pm1$, and $(-1)^{\beta_{\sigma'}(Z_0)}=-(-1)^{\beta_\sigma(Z_0)}$. Every other cycle $Z\in C$ is vertex-disjoint from $Z_0$, so it does not contain $e$, and $\beta_{\sigma'}(Z)=\beta_\sigma(Z)$. Therefore
	\[
	\prod_{Z\in C}(-1)^{\beta_{\sigma'}(Z)}=-\prod_{Z\in C}(-1)^{\beta_\sigma(Z)} .
	\]

	\emph{Step 4: conclusion.} The two terms of each pair $\{\sigma,\sigma'\}$ cancel, so $\sum_\sigma\prod_{Z\in C}(-1)^{\beta_\sigma(Z)}=0$. By Step 1, the average of $\det A^\sigma(G,\w)$ is $M(G;\w)$.
\end{proof}

Yan, Yeh and Zhang \cite[Theorem~15]{YanYehZhang2005} proved Proposition~\ref{prop:orient-average} in the form
\[
M_G(x)=2^{-|E(G)|}\sum_{\sigma}\det\big(xI+iS(G^\sigma)\big),
\]
where $S(G^\sigma)$ is the skew-adjacency matrix of $G^\sigma$, deducing it from the fact that the average of $\det S(G^\sigma)$ is the number of perfect matchings; Gong and Xu \cite[Theorem~3.2]{GongXu2012} extended it to graphs with weighted edges, and Greaves, Mohar and O \cite[Lemma~2.1]{GMO2019} stated it for the Hermitian adjacency matrix $iS(G^\sigma)$. By the identity of Lemma~\ref{L8}, whose proof applies to any orientation, these forms are equivalent to the statement above. It is the analogue for orientations of the theorem of Godsil and Gutman for signings \cite[Corollary~2.2]{God-81}. We have included the short proof because it shows, through the pairing of Step~2, why the even cycles cancel.

The same argument does not apply to the acyclic orientations induced by labellings, because reversing an edge of an acyclic orientation may create a directed cycle, so the partner $\sigma'$ of an acyclic orientation need not be acyclic. For instance, if a $4$-cycle $abcd$ is oriented as $a\to b\to c\to d$ and $a\to d$, reversing the edge $ad$ gives the directed cycle $a\to b\to c\to d\to a$, which is not induced by any labelling. Over labellings the terms of the even cycles therefore do not cancel, and what survives are the weights $z^*_k$ of Theorem~\ref{thm:average}. Theorem~\ref{thm:converse} can be restated as follows.

\begin{corollary}\label{cor:average}
	$\bar A(G;\w)=M(G;\w)$ if and only if $G$ has no cycle of even length.
\end{corollary}

\begin{proof}
	If $G$ has no even cycles, then $\bar A=M$ by Corollary~\ref{cor:noeven}. Otherwise let $k$ be the smallest length of an even cycle and $\mathcal{C}_k$ the set of such cycles. As in the proof of Theorem~\ref{thm:converse}, the coefficient of $w_1^{n-k}w_2^{k/2}$ in $\bar A(G;\w)-M(G;\w)$ is $2t_{k-1}|\mathcal{C}_k|\neq0$.
\end{proof}

By Corollary~\ref{cor:HL}, $M(G;x,-1)$ has only real roots. We have checked that the same holds for $\bar A(G;x,-1)$ for all connected graphs with at most $7$ vertices; since $\F_{\mathrm{cyc}}$ is multiplicative over components, this covers all graphs with at most $7$ vertices. For instance, $\bar A(C_4;x,-1)=x^4-4x^2+\tfrac43$ has the real roots $x=\pm\big(2\pm\sqrt{8/3}\big)^{1/2}$. This suggests the following.

\begin{conjecture}\label{conj:Abar-real}
	For every graph $G$, the polynomial $\bar A(G;x,-1)$ has only real roots.
\end{conjecture}

\begin{remark}[A question]\label{rem:Abar-det}
	The polynomial $\bar A(G;\w)$ is a symmetrization of the determinant over all labellings. Is it itself a determinant, that is, is $\bar A(G;\w)=\det(w_1I_n+sX)$ for some real skew-symmetric matrix $X=X(G)$ supported on the edges of $G$ and canonically attached to $G$? A positive answer would prove Conjecture~\ref{conj:Abar-real}, as in the proof of Corollary~\ref{cor:HL}: setting $s=i$ and $w_1=x$ gives $\bar A(G;x,-1)=\det(xI_n+iX)$, and $iX$ is Hermitian. The converse need not hold, so Conjecture~\ref{conj:Abar-real} could be true even if the answer is negative.
\end{remark}

\subsection{Unicyclic graphs}

A connected graph $G$ of order $n$ is \emph{unicyclic} if it has exactly $n$ edges; equivalently, $G$ has a unique cycle, which we denote by $C_g$, where $g$ is its length. Then $F_0=G-V(C_g)$ is a forest. By Lemma~\ref{lem:fcyc}, $\F_{\mathrm{cyc}}(G;\w,\mathbf z)=M(G;\w)+z_g\,M(F_0;\w)$, a decomposition studied from the point of view of graph reconstruction in \cite{Rec}.

\begin{proposition}\label{prop:unicyclic-det}
	Let $G$ be unicyclic with unique cycle $C_g$ and $F_0=G-V(C_g)$. If $g$ is odd, then $\det A(G,\lambda,\w)=M(G;\w)$ for every labelling $\lambda$. If $g$ is even, then for every labelling $\lambda$,
	\[
	\det A(G,\lambda,\w)=M(G;\w)-2(-1)^{\invo_\lambda(C_g)}\,w_2^{g/2}\,M(F_0;\w),
	\]
	and $\bar A(G;\w)=M(G;\w)+2t_{g-1}w_2^{g/2}M(F_0;\w)$.
\end{proposition}

\begin{proof}
	The only possible family in~\eqref{eq:det} is $\{C_g\}$, when $g$ is even, and it contributes the term $(-1)^{\invo_\lambda(C_g)}(-2)\,w_2^{g/2}\,M(G-C_g;\w)$, where $G-C_g=F_0$. The formula for $\bar A$ is Theorem~\ref{thm:average}.
\end{proof}

\begin{remark}\label{rem:unicyclic-two}
	When $g$ is even, both parities of $\invo_\lambda(C_g)$ occur, so $\det A(G,\lambda,\w)$ takes exactly the two values $M(G;\w)\mp2\,w_2^{g/2}M(F_0;\w)$. Indeed, write $C_g=v_1v_2\cdots v_g$ and let $\lambda$ be a labelling with $\lambda(v_i)=i$ for $1\le i\le g$, the remaining vertices receiving the labels $g+1,\dots,n$. Going around $C_g$ as $v_1\to v_2\to\cdots\to v_g\to v_1$, the only step that decreases the label is $v_g\to v_1$, so $\invo_\lambda(C_g)=1$. Let $\lambda'$ be obtained from $\lambda$ by exchanging the labels of $v_2$ and $v_3$, so that $\lambda'(v_1)=1$, $\lambda'(v_2)=3$, $\lambda'(v_3)=2$ and $\lambda'(v_i)=i$ for $4\le i\le g$ (recall that $g\ge4$). Now the steps that decrease the label are $v_2\to v_3$ and $v_g\to v_1$, so $\invo_{\lambda'}(C_g)=2$.

	In particular, both values of the determinant of a unicyclic graph are specializations of $\F_{\mathrm{cyc}}(G;\w,\mathbf z)$, obtained with $z_g=-2(-1)^{\invo_\lambda(C_g)}w_2^{g/2}$. In \cite{Rec} it is shown that, within the class of unicyclic graphs, $\F_{\mathrm{cyc}}$ is determined by the multiset $\{\F_{\mathrm{cyc}}(G-v;\w,\mathbf z):v\in V(G)\}$; consequently, the girth $g$ and the polynomials $M(G;\w)$ and $M(F_0;\w)$, hence both values of $\det A(G,\lambda,\w)$ and $\bar A(G;\w)$, are determined by that multiset.
\end{remark}

\begin{remark}[Reconstruction of $\bar A$]\label{rem:Abar-recon}
	Since the weights $z^*_k$ do not involve $w_1$, Theorem~\ref{T4} gives $\partial\bar A(G;\w)/\partial w_1=\sum_v\bar A(G-v;\w)$; for a single labelling the analogous identity
	\[
	\frac{\partial\det A(G,\lambda,\w)}{\partial w_1}=\sum_v\det A(G-v,\lambda,\w)
	\]
	is Jacobi's formula. Hence the \emph{vertex deck} of $\bar A$, that is, the multiset $\{\bar A(G-v;\w):v\in V(G)\}$, determines every term of $\bar A(G;\w)$ except the one free of $w_1$, which is $w_2^{n/2}$ times the average of $\det B(G,\lambda)=\operatorname{Pf}(B(G,\lambda))^2$ over labellings, the square of a Pfaffian. This plays the role that the number of perfect matchings plays for $M$ \cite{Rec}. As for $M$, the vertex deck does not determine $\bar A$ in general: the cards of $C_6$ and of $C_3\sqcup C_3$ have no even cycles, so their averages coincide with their matching polynomials, which agree, whereas $\bar A(C_6;\w)=M(C_6;\w)+\tfrac{4}{15}w_2^3$ and $\bar A(C_3\sqcup C_3;\w)=M(C_3\sqcup C_3;\w)$, and these differ. Whether $\bar A$ is determined by its vertex deck within the class of unicyclic graphs is open. The method of \cite{Rec} does not apply directly: it uses the variable $z_g$ in $\F_{\mathrm{cyc}}(G;\w,\mathbf z)=M(G;\w)+z_g\,M(F_0;\w)$ to separate the contribution of the cycle from $M(G;\w)$, and this separation is lost after the specialization $z_g=2t_{g-1}w_2^{g/2}$.
\end{remark}

\section*{Declaration of generative AI and AI-assisted technologies in the writing process}
During the preparation of this work the author used Claude (Anthropic) to edit the language, to check and restructure proofs, to search the literature, and to write scripts for the computational verifications. After using this tool, the author reviewed and edited the content as needed and takes full responsibility for the content of the publication.

\section*{Declaration of competing interest}
The author declares that he has no known competing financial interests or personal relationships that could have appeared to influence the work reported in this paper.

\end{document}